\documentclass[12pt,reqno]{amsart}
\usepackage[letterpaper,left=1in,right=1in,top=1.05in,bottom=1.05in]{geometry}
\usepackage{amsmath,amssymb,amsthm}
\usepackage[hidelinks,bookmarksnumbered]{hyperref}
\allowdisplaybreaks[1]

\newtheorem{thm}{Theorem}[section]
\newtheorem{prop}[thm]{Proposition}
\newtheorem{lem}[thm]{Lemma}
\newtheorem{cor}[thm]{Corollary}
\theoremstyle{definition}
\newtheorem{defn}[thm]{Definition}
\newtheorem{rem}[thm]{Remark}
\numberwithin{equation}{section}

\newcommand{\F}{\mathbb F}
\newcommand{\M}{\mathcal M}
\newcommand{\B}{\mathcal B}
\newcommand{\N}{\mathcal N}
\newcommand{\A}{\mathcal A}
\newcommand{\Q}{\mathcal Q}
\newcommand{\OO}{\mathcal O}
\newcommand{\U}{\mathcal U}
\newcommand{\PP}{\mathcal P}
\newcommand{\D}{\mathcal D}
\newcommand{\RR}{\mathcal R}
\newcommand{\Nat}{\mathbb N}
\newcommand{\C}{\mathbb C}
\newcommand{\E}{\mathbb E}
\newcommand{\bzero}{\mathcal B^\omega}
\newcommand{\mzero}{\mathcal M^\omega}
\newcommand{\Tr}{\operatorname{Tr}}
\newcommand{\tr}{\operatorname{tr}}
\newcommand{\eps}{\varepsilon}
\newcommand{\orb}{\mathrm{orb}}
\newcommand{\sa}{\mathrm{sa}}
\newcommand{\Mat}{M_n(\C)_{\sa}}
\newcommand{\nt}[1]{\lVert #1\rVert_{2,n}}
\newcommand{\wk}{\xrightarrow{\ \mathrm{w}\ }}
\newcommand{\ip}[2]{\langle #1,#2\rangle}
\newcommand{\cyc}{\#}
\newcommand{\wlim}{\mathop{\mathrm{w\text{-}lim}}}

\newenvironment{conditions}{\begin{enumerate}\setlength{\itemsep}{2pt}}{\end{enumerate}}

\begin{document}

\title[Popa's multiple mixing conjecture]{On Popa's multiple mixing conjecture for interpolated free group factors}

\begin{abstract}
Let $1<t\leq\infty$ and let $\B$ be a maximal amenable von Neumann
subalgebra of the interpolated free group factor $\M=L(\F_t)$. In this
paper, we prove that the inclusion $\B\subseteq\M$ has the multiple
mixing property formulated by Popa in Conjecture~5.4 of \cite{P21}: for
every $k\geq1$, every $x_0,\ldots,x_k\in\M\ominus\B$ and all bounded
sequences $(b_{j,n})_{n\geq1}$ in $\B$ converging weakly to zero,
$1\leq j\leq k$, we have
$\lim_{n\to\infty}\|E_{\B}(x_0b_{1,n}x_1\cdots b_{k,n}x_k)\|_2=0$.
Equivalently, $\M$ and the tracial ultrapower $\bzero$ are free with
amalgamation over $\B$ in $\mzero$. As the first application, we show
that $\M\cap\bigcap_{s>0}W^*(\B,X+sS)=\B$ for every finite self-adjoint
tuple $X$ in $\M$ and every free semicircular family $S$ which is free
from $\M$. As the second application, we show that the von Neumann
algebra generated by $\M$ and $\bzero$ in $\mzero$ is canonically
isomorphic to the amalgamated free product $\M*_{\B}\bzero$.
\end{abstract}

\author{Jiangxu Yang}
\address{School of Mathematical Sciences, Hebei Normal University, Shijiazhuang, Hebei, 050024, China}
\email{young2333333@gmail.com}


\maketitle
\markboth{POPA'S MULTIPLE MIXING CONJECTURE}{POPA'S MULTIPLE MIXING CONJECTURE FOR INTERPOLATED FREE GROUP FACTORS}

\section{Introduction}

How much of the position of a free factor in a tracial free product can
one recover from maximal amenability? Consider the free group
$\F_2=\langle a,b\rangle$ and the abelian von Neumann subalgebra
$L(\langle a\rangle)$ of the free group factor $L(\F_2)$ generated by
the first generator. Popa proved in \cite{P83} that
$L(\langle a\rangle)$ is maximal injective in $L(\F_2)$. In this example
the free product decomposition
\[
 L(\F_2)=L(\langle a\rangle)*L(\langle b\rangle)
\]
gives much more than maximal amenability: it imposes strong
restrictions on alternating products. In particular, if
$x_0,\ldots,x_k\in L(\F_2)$ are orthogonal to $L(\langle a\rangle)$ and
unitaries of $L(\langle a\rangle)$ which tend weakly to zero are
inserted between successive $x_i$'s, then the conditional expectation
of the product onto $L(\langle a\rangle)$ tends to zero in $2$-norm.

The same question can be asked for an arbitrary maximal amenable
subalgebra $\B$ of an interpolated free group factor $L(\F_t)$. This
question was asked by Popa in \cite{P21}. Recall that for a von Neumann
subalgebra $\B$ of a tracial von Neumann algebra $(\M,\tau)$ and
$k\geq1$, the inclusion $\B\subseteq\M$ is said to be \emph{$k$-mixing}
if
\[
 \lim_{u_1,\ldots,u_k\to0}\|E_{\B}(x_0u_1x_1\cdots u_kx_k)\|_2=0
 \qquad (x_0,\ldots,x_k\in\M\ominus\B),
\]
where the unitaries $u_1,\ldots,u_k$ of $\B$ tend to zero in the weak
operator topology, and \emph{multiple mixing} if it is $k$-mixing for
every $k\geq1$ (see Definition~\ref{mixdef}). In
\cite[Theorem~4.7]{P21}, Popa constructed a hyperfinite subfactor with
the multiple mixing property inside any irreducible subfactor of a
separable type $\mathrm{II}_1$ factor. That construction leaves open the
behavior of a \emph{prescribed} maximal amenable subalgebra, and Popa
conjectured that every maximal amenable subalgebra of $L(\F_t)$ is
multiple mixing \cite[Conjecture~5.4]{P21}.

For $k=1$ the mixing condition was studied by Jolissaint and Stalder
\cite{JS} and by Cameron, Fang and Mukherjee \cite{CFM}; in
\cite[Theorem~3.3]{CFM} it is shown that the condition formulated with
weakly null unitaries implies the corresponding statement for bounded
weakly null sequences. Hayes, Jekel and Kunnawalkam Elayavalli proved
in \cite[Theorem~1.1]{HJK} that for a maximal amenable subalgebra $\B$
of $\M=L(\F_t)$ the $\B$-$\B$ bimodule $L^2(\M)\ominus L^2(\B)$ embeds
in a direct sum of copies of the coarse bimodule
$L^2(\B)\otimes L^2(\B)$; this is the coarseness assertion of
\cite[Conjecture~5.2(a)]{P21}. By Popa's bimodule argument
\cite[Proposition~2.6.3(a)]{P21}, coarseness gives $1$-mixing. A natural
question is the following: what happens for $k\geq2$? This question is
much more interesting and difficult. Already for $k=2$, an attempt to
replace $x_1$ in the $1$-mixing estimate by $x_1u_2x_2$ would require
control over a coefficient which varies with $u_2$, and the choice
$u_1=u$, $u_2=u^*$ is allowed, so that no hypothesis is available on
the product $u_1u_2$. One of the main goals of this paper is to settle
this question.

In this paper, we prove the following result.

\begin{thm}[Main Theorem]\label{main}
Let $1<t\leq\infty$, let $\M=L(\F_t)$ and let $\B\subseteq\M$ be a
maximal amenable von Neumann subalgebra. Then
\begin{conditions}
\item the inclusion $\B\subseteq\M$ is multiple mixing, i.e., it is
$k$-mixing for every $k\geq1$;
\item for every $k\geq1$, every $x_0,\ldots,x_k\in\M\ominus\B$ and all
bounded sequences $(b_{j,n})_{n\geq1}$ in $\B$ with $b_{j,n}\wk0$
for $1\leq j\leq k$,
\begin{equation}\label{mix}
 \lim_{n\to\infty}\|E_{\B}(x_0b_{1,n}x_1\cdots b_{k,n}x_k)\|_2=0;
\end{equation}
\item for every free ultrafilter $\omega$ on $\Nat$, the diagonal copy
of $\M$ and the tracial ultrapower $\bzero$ are free with amalgamation
over $\B$ in $\mzero$.
\end{conditions}
\end{thm}

This result is inspired by \cite{P21}. To prove this theorem, we combine
three ingredients. The first is Popa's free independence theorem
\cite{P95,P14}, which provides, inside a second ultrapower
$\D=\M^\nu$, a free semicircular family $S$ which is free from $\M$.
The second is a new estimate for the $1$-bounded entropy of elements
which belong to both $\M$ and $W^*(\B,X+sS)$; it is obtained from a
Gaussian covering argument for matrix microstates. The third is the
characterization of amenable subalgebras of $L(\F_t)$ by $1$-bounded
entropy, due to Hayes, Jekel and Kunnawalkam Elayavalli
\cite[Theorem~2.6 and Corollary~3.1]{HJK}, which plays an important
role in the proof.

We briefly explain how these ingredients are put together. By a
standard argument, the three assertions of Theorem~\ref{main} are
equivalent, and they follow from the identity
\begin{equation}\label{introword}
 E_{\M}(\beta_1x_1\beta_2\cdots x_{m-1}\beta_m)=0
\end{equation}
for $\beta_1,\ldots,\beta_m\in\bzero\ominus\B$ and
$x_1,\ldots,x_{m-1}\in\M\ominus\B$, where $E_{\M}$ is the conditional
expectation of $\mzero$ onto $\M$. We prove \eqref{introword} by
induction on $m$. Let $y$ be the left side of \eqref{introword}. When
each $x_j$ is replaced by $x_j+sS_j$, all the terms containing some
$S_j$ have zero expectation onto $\D$, by the induction hypothesis and
by orthogonality of reduced words in a free product. Hence
$y\in\M\cap W^*(\B,x_1+sS_1,\ldots,x_{m-1}+sS_{m-1})$ for every $s>0$.
The entropy estimate shows that this forces $y\in\B$. A trace
computation, which uses the induction hypothesis once more, shows that
$y$ is orthogonal to $\B$. Thus $y=0$.

We mention the following results as applications of the main theorem
and of its proof.

\begin{thm}\label{introintersect}
Let $1<t\leq\infty$ and let $\B$ be a maximal amenable von Neumann
subalgebra of $\M=L(\F_t)$. Let $X=(x_1,\ldots,x_d)$ be a tuple of
self-adjoint elements of $\M$ and let $S=(S_1,\ldots,S_d)$ be a free
standard semicircular family, in a tracial von Neumann algebra
containing $\M$, which is free from $\M$. Then
\[
 \M\cap\bigcap_{s>0}W^*(\B,x_1+sS_1,\ldots,x_d+sS_d)=\B .
\]
\end{thm}

\begin{thm}\label{introamalgam}
Let $\B\subseteq\M=L(\F_t)$ be as in Theorem~\ref{main} and let $\omega$
be a free ultrafilter on $\Nat$. Then there is a trace-preserving
$*$-isomorphism of the amalgamated free product $\M*_{\B}\bzero$ onto
$W^*(\M,\bzero)\subseteq\mzero$ which restricts to the given embeddings
on $\M$ and on $\bzero$.
\end{thm}

The organization of this paper is as follows. Section~\ref{prelim}
below is devoted to the definitions and lemmas which will be used: weak
convergence in tracial von Neumann algebras, diffuse and amenable
algebras, tracial ultrapowers, freeness, coarse bimodules, matrix
microstates and $1$-bounded entropy, and Gaussian random matrices. We
also state there the results from the literature on which the paper
depends. In Section~\ref{formulations} we prove that the three
assertions of the main theorem are equivalent. In Section~\ref{secindep}
we recall Popa's coarse bimodule argument and construct the semicircular
family in an iterated ultrapower. In Section~\ref{estimate} we prove
the entropy estimate and the intersection formula. In
Section~\ref{proofs} we prove the main theorem stated above and, as
applications, Theorem~\ref{introintersect} and
Theorem~\ref{introamalgam}.

We refer to \cite{CFM,JS,P83,P21} for interesting results on mixing and
maximal amenable subalgebras, to \cite{Ha,HJK,J} for $1$-bounded
entropy, and to \cite{MS,NS,VDN} for free probability. We refer to
\cite{KR,SS} for the basic knowledge of von Neumann algebras.

\medskip
\noindent\textbf{Notation.} Throughout this paper, a \emph{tracial von
Neumann algebra} $(\M,\tau)$ is a von Neumann algebra $\M$ with a fixed
faithful normal tracial state $\tau$. Subalgebras are von Neumann
subalgebras containing the identity, and carry the restricted trace.
$\|x\|$ is the operator norm and $\|x\|_2=\tau(x^*x)^{1/2}$. $\U(\M)$ is
the unitary group of $\M$, $(\M)_1$ its closed unit ball for the
operator norm, and $\M_{\sa}$ its self-adjoint part. $W^*(D)$ denotes
the von Neumann algebra generated by a set $D$. For a subalgebra
$\B\subseteq\M$, $E_{\B}$ is the trace-preserving conditional
expectation of $\M$ onto $\B$ and $\M\ominus\B=\ker E_{\B}$. For
$x\in\M$ we write $\operatorname{Re}x=(x+x^*)/2$ and
$\operatorname{Im}x=(x-x^*)/(2i)$. A \emph{bounded sequence} is a
sequence which is bounded in operator norm. We write $z_n\wk z$ if
$z_n\to z$ in the weak operator topology, and we say that $(z_n)$ is
\emph{weakly null} if $z_n\wk0$. $\Nat$ denotes the set of strictly
positive integers. The same letter $\tau$ is used for the trace of each
ambient algebra.

\section{Definitions and Preliminary lemmas}\label{prelim}

\subsection{Tracial von Neumann algebras and weak convergence}
Let $(\M,\tau)$ be a tracial von Neumann algebra. The Hilbert space
$L^2(\M)$ is the completion of $\M$ for the inner product
$\ip{x}{y}=\tau(y^*x)$, and $L^1(\M)$ is the completion of $\M$ for the
norm $\|x\|_1=\tau(|x|)$. The pairing $(f,z)\mapsto\tau(fz)$ identifies
$L^1(\M)$ with the predual $\M_*$. We say that $\M$ is \emph{separable},
or has \emph{separable predual}, if $L^2(\M)$ is a separable Hilbert
space. For $a,b,x,y\in\M$ and $f\in L^1(\M)$,
\begin{equation}\label{holder}
 |\tau(fx)|\leq\|f\|_1\|x\|,\qquad
 |\tau(xy)|\leq\|x\|_2\|y\|_2,\qquad
 \|axb\|_2\leq\|a\|\,\|x\|_2\,\|b\| .
\end{equation}
On bounded subsets of $\M$ the weak operator topology (of the
representation on $L^2(\M)$) coincides with the weak$^*$ topology
$\sigma(\M,\M_*)$.

For a subalgebra $\B\subseteq\M$, the conditional expectation $E_{\B}$
is the restriction to $\M$ of the orthogonal projection of $L^2(\M)$
onto $L^2(\B)$. For $b,c,d\in\B$ and $x\in\M$,
\begin{equation}\label{condexp}
 \tau(dE_{\B}(x))=\tau(dx),\quad
 E_{\B}(bxc)=bE_{\B}(x)c,\quad
 \|E_{\B}(x)\|\leq\|x\|,\quad \|E_{\B}(x)\|_2\leq\|x\|_2 ,
\end{equation}
$E_{\B}(x^*)=E_{\B}(x)^*$, and $E_{\B}E_{\N}=E_{\B}$ whenever
$\B\subseteq\N\subseteq\M$ (the tower property). An element
$x\in\M$ belongs to $\M\ominus\B$ if and only if $\tau(dx)=0$ for all
$d\in\B$. By Kaplansky's density theorem, if a unital $*$-subalgebra
$\A_0$ generates $\M$ as a von Neumann algebra, then $\A_0$ is dense in
$L^2(\M)$.

\begin{lem}\label{tests}
Let $(z_n)$ be a bounded sequence in $\M$ and let $z\in\M$.
\begin{conditions}
\item $z_n\wk z$ if and only if $\tau(az_n)\to\tau(az)$ for every
$a\in\M$.
\item If $z_n\wk z$ and $a,c\in\M$, then $az_nc\wk azc$.
\item If $z_n\in\N$ for a subalgebra $\N\subseteq\M$ and $z_n\wk z$, then
$z\in\N$.
\item If $\M$ is separable, then $(\M)_1$ with the weak operator
topology is a compact metrizable space. In particular every bounded
sequence in $\M$ has a weakly convergent subsequence.
\end{conditions}
The assertions $(1)$--$(3)$ also hold for limits along an ultrafilter.
\end{lem}
\begin{proof}
(1) On bounded sets weak convergence means
$\tau(fz_n)\to\tau(fz)$ for every $f\in L^1(\M)$; this implies the
stated condition. Conversely, for $f\in L^1(\M)$ and $a\in\M$, by
\eqref{holder},
\[
 |\tau(f(z_n-z))|\leq|\tau(a(z_n-z))|+\|f-a\|_1\big(\sup_j\|z_j\|+\|z\|\big).
\]
Since $\M$ is dense in $L^1(\M)$, the right side is arbitrarily small
for large $n$.

(2) For $a'\in\M$,
$\tau(a'az_nc)=\tau(ca'az_n)\to\tau(ca'az)=\tau(a'azc)$; apply (1).

(3) A von Neumann algebra is closed in the weak operator topology.

(4) The ball $(\M)_1$ is weak$^*$ compact by the Banach--Alaoglu
theorem. If $(f_i)_{i\geq1}$ is a norm-dense sequence in the unit ball
of $\M_*$, then $\rho(x,y)=\sum_i2^{-i}|f_i(x-y)|$ is a metric on
$(\M)_1$ defining the weak$^*$ topology.
\end{proof}

We shall repeatedly use the following elementary telescoping estimate.

\begin{lem}\label{telescope}
Let $u_1,\ldots,u_m,v_1,\ldots,v_m\in\M$ with $\|u_j\|,\|v_j\|\leq K$.
Then
\begin{align*}
 u_1\cdots u_m-v_1\cdots v_m
 &=\sum_{j=1}^m v_1\cdots v_{j-1}(u_j-v_j)u_{j+1}\cdots u_m,\\
 |\tau(u_1\cdots u_m)-\tau(v_1\cdots v_m)|
 &\leq K^{m-1}\sum_{j=1}^m\|u_j-v_j\|_2 .
\end{align*}
\end{lem}
\begin{proof}
The sum telescopes. By traciality and \eqref{holder},
\[
 |\tau(v_1\cdots v_{j-1}(u_j-v_j)u_{j+1}\cdots u_m)|
 =|\tau((u_j-v_j)u_{j+1}\cdots u_mv_1\cdots v_{j-1})|
 \leq\|u_j-v_j\|_2K^{m-1}.\qedhere
\]
\end{proof}

\subsection{Amenable and diffuse algebras, free group factors}
A von Neumann algebra $\N\subseteq B(H)$ is \emph{injective} if there is
a norm one projection of $B(H)$ onto $\N$. In this paper
\emph{amenable} means injective. A subalgebra $\B\subseteq\M$ is
\emph{maximal amenable} if it is amenable and every amenable subalgebra
$\N$ with $\B\subseteq\N\subseteq\M$ is equal to $\B$. Finite
dimensional von Neumann algebras are amenable, and a direct sum of two
amenable von Neumann algebras is amenable.

\begin{thm}[Connes \cite{C}]\label{connes}
A separable tracial von Neumann algebra $\B$ is amenable if and only if
it is hyperfinite, i.e., there is an increasing sequence of
finite dimensional unital $*$-subalgebras of $\B$ whose union is dense
in $L^2(\B)$.
\end{thm}

A tracial von Neumann algebra is \emph{diffuse} if it has no nonzero
minimal projection. A type $\mathrm{II}_1$ factor is diffuse, and so is
$e\M e$ for every nonzero projection $e$ of a type $\mathrm{II}_1$
factor $\M$. For a countable discrete group $\Gamma$, the group von
Neumann algebra $L(\Gamma)$ is generated by the left regular
representation on $\ell^2(\Gamma)$ and has the trace
$\tau(x)=\ip{x\delta_e}{\delta_e}$. The free group factors are
$L(\F_n)$, $2\leq n\leq\infty$, where $\F_\infty$ is the free group on
countably many generators. For $1<t<\infty$ we use the
\emph{interpolated free group factors} $L(\F_t)$ of Dykema \cite{D} and
R\u{a}dulescu; they are separable type $\mathrm{II}_1$ factors which
coincide with the free group factors when $t$ is an integer.The following lemma is well known. 

\begin{lem}\label{diffuse}
Let $\M$ be a type $\mathrm{II}_1$ factor. Then every maximal amenable
subalgebra $\B$ of $\M$ is diffuse.
\end{lem}

The following lemma is well known. We provide a complete proof for the
reader's convenience.

\begin{lem}\label{unitaries}
Let $\B$ be a diffuse separable tracial von Neumann algebra. Then the
unitary group $\U(\B)$ is dense in the unit ball $(\B)_1$ for the weak
operator topology.
\end{lem}
\begin{proof}
Let $K$ be the weak closure of $\U(\B)$ in $(\B)_1$. It is closed in
operator norm.

\emph{Step 1: scalars.} Let $p\in\B$ be a nonzero projection and
$0\leq t\leq1$. The algebra $p\B p$ is diffuse, so it contains a
diffuse abelian subalgebra $\A$ with unit $p$, which we identify with
$L^\infty[0,1]$ in such a way that $\tau(g)=\tau(p)\int_0^1g(u)\,du$
\cite[Chapter~3]{SS}. Let $v_n\in\A$ be the function equal to $1$ on
$\{u:nu-\lfloor nu\rfloor<(1+t)/2\}$ and to $-1$ elsewhere. Then
$v_n=v_n^*$, $v_n^2=p$, and $\int_I v_n\,du\to t|I|$ for every interval
$I\subseteq[0,1]$, because the integral of $v_n$ over an interval
$[j/n,(j+1)/n]$ is $t/n$ and at most two such intervals meet $I$ without
being contained in it. Since step functions are dense in $L^1[0,1]$ and
$\|v_n\|\leq1$, we get $\int_0^1v_ng\,du\to t\int_0^1g\,du$ for every
$g\in L^1[0,1]$.

\emph{Step 2: positive contractions with finite spectrum.} Let
$a=\sum_{i=1}^lt_ip_i$ with $0\leq t_i\leq1$ and nonzero projections
$p_i\in\B$ of sum $1$. Take $v_{i,n}\in\A_i\subseteq p_i\B p_i$ as in
Step~1 for $(p_i,t_i)$, and put $u_n=\sum_iv_{i,n}$. Then $u_n$ is a
self-adjoint unitary of $\B$. For $c\in\B$,
\[
 \tau(cu_n)=\sum_{i=1}^l\tau\big(E_{\A_i}(p_icp_i)v_{i,n}\big)
 \longrightarrow\sum_{i=1}^lt_i\tau\big(E_{\A_i}(p_icp_i)\big)=\tau(ca).
\]
Hence $u_n\wk a$ by Lemma~\ref{tests}, and $a\in K$.

\emph{Step 3: the general case.} By the spectral theorem, every positive
contraction is a norm limit of elements as in Step~2, so it belongs to
$K$. Let $x\in(\B)_1$ with polar decomposition $x=v|x|$. Since $\B$ is
finite, the projections $1-v^*v$ and $1-vv^*$ are equivalent in $\B$,
so there is a unitary $w\in\B$ with $x=w|x|$. If unitaries $u_n$
converge weakly to $|x|$, then the unitaries $wu_n$ converge weakly to
$x$ by Lemma~\ref{tests}(2). Thus $K=(\B)_1$.
\end{proof}

\subsection{Mixing}
The following definition is due to Popa.

\begin{defn}[Definition 4.6 in \cite{P21}]\label{mixdef}
Let $\B$ be a diffuse subalgebra of a tracial von Neumann algebra
$\M$ and let $k\geq1$. The inclusion $\B\subseteq\M$ is \emph{$k$-mixing}
if for all $x_0,\ldots,x_k\in\M\ominus\B$ and every $\eps>0$ there is a
neighborhood $V$ of $0$ in $\B$ for the weak operator topology such
that
\begin{equation}\label{popamix}
 \|E_{\B}(x_0u_1x_1\cdots u_kx_k)\|_2<\eps
 \qquad\text{for all }u_1,\ldots,u_k\in\U(\B)\cap V .
\end{equation}
It is \emph{multiple mixing} if it is $k$-mixing for every $k\geq1$.
\end{defn}

The limit in this definition is joint: one neighborhood must work for
all $k$ entries simultaneously, and no condition is placed on the
products of the $u_i$. Since $\B$ is diffuse, $\U(\B)\cap V$ is not
empty, by Lemma~\ref{unitaries}.

\subsection{Tracial ultrapowers}
A \emph{free ultrafilter} on $\Nat$ is a family $\omega$ of subsets of
$\Nat$ which is closed under finite intersections and under supersets,
contains exactly one of $D$ and $\Nat\smallsetminus D$ for every
$D\subseteq\Nat$, and contains no finite set. Every infinite subset of
$\Nat$ belongs to some free ultrafilter. Every bounded sequence of
scalars, and more generally every sequence in a compact Hausdorff
space, has a unique limit along $\omega$. For a tracial von Neumann
algebra $(\M,\tau)$ put
\[
 \mzero=\ell^\infty(\Nat,\M)/\mathcal I_\omega,\qquad
 \mathcal I_\omega=\big\{(z_n)\in\ell^\infty(\Nat,\M):
     \lim_{n\to\omega}\|z_n\|_2=0\big\}.
\]
We write $(z_n)^\omega$ for the class of a bounded sequence $(z_n)$.
With the trace $\tau((z_n)^\omega)=\lim_{n\to\omega}\tau(z_n)$, the
\emph{tracial ultrapower} $\mzero$ is a tracial von Neumann algebra, and
$\|(z_n)^\omega\|_2=\lim_{n\to\omega}\|z_n\|_2$ \cite[Appendix~A]{SS}.
The algebra $\M$ embeds in $\mzero$ as the constant sequences; we call
this the \emph{diagonal copy} of $\M$. For a subalgebra $\B\subseteq\M$,
$\bzero$ is identified with the subalgebra of classes of bounded
sequences in $\B$. Thus
$\B\subseteq\M\subseteq\mzero$ and $\B\subseteq\bzero\subseteq\mzero$.
More generally, for a sequence $(\M_l,\tau_l)$ of tracial von Neumann
algebras the \emph{tracial ultraproduct} $\prod_{l\to\omega}\M_l$ is
defined in the same way. A tracial ultraproduct of finite factors is a
finite factor \cite[Appendix~A]{SS}.

\begin{lem}\label{twoexps}
Let $\B\subseteq\M$ and $z=(z_n)^\omega\in\mzero$. Then
\begin{equation}\label{twoexpseq}
 E_{\M}(z)=\wlim_{n\to\omega}z_n,\qquad
 E_{\bzero}(z)=(E_{\B}(z_n))^\omega .
\end{equation}
Consequently:
\begin{conditions}
\item $\|E_{\bzero}(z)\|_2=\lim_{n\to\omega}\|E_{\B}(z_n)\|_2$;
\item if $\beta=(b_n)^\omega\in\bzero$, then
$E_{\M}(\beta)=E_{\B}(\beta)=\wlim_{n\to\omega}b_n\in\B$, and
$\beta\in\bzero\ominus\B$ if and only if $b_n\to0$ weakly along
$\omega$;
\item $\bzero\ominus\B\subseteq\mzero\ominus\M$.
\end{conditions}
\end{lem}
\begin{proof}
The weak limit $z_0=\wlim_{n\to\omega}z_n$ exists in $\M$ because closed
balls of $\M$ are weakly compact. For $a\in\M$ we have
$\tau(az)=\lim_{n\to\omega}\tau(az_n)=\tau(az_0)$, which characterizes
$E_{\M}(z)$. The element $e=(E_{\B}(z_n))^\omega$ is well defined,
because $\|E_{\B}(z_n)\|\leq\|z_n\|$ and
$\|E_{\B}(z_n)-E_{\B}(z_n')\|_2\leq\|z_n-z_n'\|_2$. It belongs to
$\bzero$, and for $v=(d_n)^\omega\in\bzero$,
\[
 \tau(ve)=\lim_{n\to\omega}\tau(d_nE_{\B}(z_n))
 =\lim_{n\to\omega}\tau(d_nz_n)=\tau(vz).
\]
Hence $e=E_{\bzero}(z)$. Now (1) follows from the formula for the
$2$-norm in $\mzero$. For (2), the weak limit of $(b_n)$ along $\omega$
belongs to $\B$, so $E_{\M}(\beta)\in\B$ and
$E_{\B}(\beta)=E_{\B}(E_{\M}(\beta))=E_{\M}(\beta)$. Finally (3) follows
from (2).
\end{proof}

\begin{lem}\label{extract}
Let $\B$ be separable, let $(b_{j,n})_n$, $1\leq j\leq k$, be bounded
sequences in $\B$ which converge weakly to zero along $\omega$, and let
$D\in\omega$. Then there are $n_1<n_2<\cdots$ in $D$ such that
$b_{j,n_l}\wk0$ as $l\to\infty$, for every $j$.
\end{lem}
\begin{proof}
Choose a norm-dense sequence $(\varphi_i)_{i\geq1}$ in $\B_*$. For each
$l\geq1$ the set
\[
 D_l=D\cap\bigcap_{\substack{1\leq i\leq l\\1\leq j\leq k}}
     \{n:|\varphi_i(b_{j,n})|<1/l\}
\]
belongs to $\omega$, hence is infinite. Choose inductively $n_l\in D_l$
with $n_l>n_{l-1}$. Then $\varphi_i(b_{j,n_l})\to0$ as $l\to\infty$ for
all $i$ and $j$. Since the sequences are bounded and $(\varphi_i)$ is
dense in $\B_*$, we get $\varphi(b_{j,n_l})\to0$ for every
$\varphi\in\B_*$.
\end{proof}

\subsection{Freeness and free products}

\begin{defn}\label{free}
Let $\B\subseteq\A_i\subseteq\N$, $i\in I$, be subalgebras of a tracial
von Neumann algebra $\N$. The family $(\A_i)_{i\in I}$ is \emph{free
with amalgamation over $\B$} if
\[
 E_{\B}(a_1a_2\cdots a_l)=0
\]
whenever $l\geq1$, $a_j\in\A_{i_j}\ominus\B$ and $i_j\ne i_{j+1}$ for
$1\leq j<l$. For $\B=\C1$ we simply say that the algebras are
\emph{free}; in this case the condition reads $\tau(a_1\cdots a_l)=0$
for alternating products of elements of trace zero. Sets of elements
are free if the von Neumann algebras they generate are free.
\end{defn}

Freeness is associative: if $\A_1,\ldots,\A_{j-1}$ are free and $\A_j$
is free from $W^*(\A_1,\ldots,\A_{j-1})$ for $j=2,\ldots,d$, then
$\A_1,\ldots,\A_d$ are free \cite[Lecture~5]{NS}. If $\A_1$ and $\A_2$
are free in $\N$ and generate $\N$, then $\N$ is the \emph{tracial free
product} $\A_1*\A_2$. A product $a_1\cdots a_l$ is a \emph{reduced
word} if each $a_j$ has trace zero and belongs to $\A_1$ or to $\A_2$,
with consecutive letters in different algebras.

\begin{prop}[Sections 1.5--1.6 in \cite{VDN}]\label{fock}
Let $\A_1$ and $\A_2$ be free subalgebras of $(\N,\tau)$ with
$\N=W^*(\A_1,\A_2)$, and put $H_i=L^2(\A_i)\ominus\C1$. Then
\[
 L^2(\N)=\C1\oplus\bigoplus_{l\geq1}\ \bigoplus_{i_1\ne i_2\ne\cdots\ne i_l}
 H_{i_1}\otimes H_{i_2}\otimes\cdots\otimes H_{i_l},
\]
where a reduced word $a_1\cdots a_l$ with $a_j\in\A_{i_j}$ corresponds
to the vector $a_1\otimes\cdots\otimes a_l$. In particular, reduced
words with different patterns $(i_1,\ldots,i_l)$ are orthogonal, and
for two reduced words with the same pattern,
$\ip{a_1\cdots a_l}{a_1'\cdots a_l'}=\prod_{j=1}^l\ip{a_j}{a_j'}$.
\end{prop}

For subalgebras $\B\subseteq\A_1$ and $\B\subseteq\A_2$ of tracial von
Neumann algebras, the \emph{amalgamated free product}
$(\A_1*_{\B}\A_2,\tau)$ is a tracial von Neumann algebra generated by
trace-preserving copies of $\A_1$ and $\A_2$ which coincide on $\B$ and
are free with amalgamation over $\B$ \cite[Section~3.8]{VDN}.

\subsection{Semicircular families and pairings}
A \emph{standard semicircular element} is a self-adjoint element $S$ of
a tracial von Neumann algebra whose distribution is the probability
measure $(2\pi)^{-1}\sqrt{4-u^2}\,1_{[-2,2]}(u)\,du$, i.e.,
$\tau(S^m)=(2\pi)^{-1}\int_{-2}^2u^m\sqrt{4-u^2}\,du$ for all
$m\geq0$. Then $\tau(S)=0$, $\tau(S^2)=1$ and $\|S\|=2$. A \emph{free
standard semicircular family} is a tuple $S=(S_1,\ldots,S_d)$ of
standard semicircular elements which are free. For
$X=(x_1,\ldots,x_d)$ and $s>0$ we write
$X+sS=(x_1+sS_1,\ldots,x_d+sS_d)$.

A \emph{pairing} of $\{1,\ldots,m\}$, $m=2h$, is a partition into $h$
blocks of two elements. We identify it with the permutation $\pi$ which
exchanges the two elements of each block. It is \emph{noncrossing} if
there are no $j_1<j_2<j_3<j_4$ with $\pi(j_1)=j_3$ and $\pi(j_2)=j_4$.
Let $\gamma=(1\ 2\ \cdots\ m)$ be the long cycle and let $\cyc\sigma$
be the number of cycles of a permutation $\sigma$. For indices
$i_1,\ldots,i_m\in\{1,\ldots,d\}$ we say that $\pi$ \emph{respects $i$}
if $i_{\pi(j)}=i_j$ for all $j$.

\begin{prop}[Lectures 8 and 14 in \cite{NS}]\label{freewick}
Let $S=(S_1,\ldots,S_d)$ be a free standard semicircular family which
is free from a subalgebra $\A$ of $(\N,\tau)$. For $m=2h\geq2$, indices
$i_1,\ldots,i_m$ and $a_1,\ldots,a_m\in\A$,
\[
 \tau(S_{i_1}a_1S_{i_2}a_2\cdots S_{i_m}a_m)
 =\sum_{\pi}\ \prod_{(j_1\,\cdots\,j_v)\in\mathrm{Cycles}(\pi\gamma)}
   \tau(a_{j_1}\cdots a_{j_v}),
\]
where the sum is over the noncrossing pairings $\pi$ of
$\{1,\ldots,m\}$ respecting $i$. For odd $m$ the left side is zero.
\end{prop}

\subsection{Bimodules}
Let $\B$ be a tracial von Neumann algebra. A \emph{$\B$-$\B$ bimodule}
is a Hilbert space $H$ with commuting normal unital representations of
$\B$ and of its opposite algebra, written $\xi\mapsto b\xi c$. The
\emph{coarse bimodule} is $L^2(\B)\otimes L^2(\B)$ with
\[
 b(\xi\otimes\eta)c=b\xi\otimes\eta c .
\]
If $\B\subseteq\M$, then $L^2(\M)\ominus L^2(\B)$ is a $\B$-$\B$
bimodule for left and right multiplication. The inclusion is called
\emph{coarse} if this bimodule embeds, by a $\B$-$\B$ bimodular
isometry, in a direct sum of copies of the coarse bimodule.

\subsection{Matrix microstates and \texorpdfstring{$1$}{1}-bounded entropy}
We recall the orbital description of $1$-bounded entropy
\cite{Ha}, \cite[Appendix~A]{HJK}. For $n\geq1$ put $H_n=\Mat$, the real
vector space of self-adjoint $n\times n$ matrices, $\tr_n=n^{-1}\Tr$,
and $\nt{A}=\tr_n(A^*A)^{1/2}$; $\U(n)$ is the group of unitary
$n\times n$ matrices. For a self-adjoint tuple $U=(u_i)_{i\in I}$ in
$\M$, its \emph{law} $\lambda_U$ is the functional
$p\mapsto\tau(p(U))$ on the algebra of noncommutative polynomials in
self-adjoint indeterminates $(t_i)_{i\in I}$; each polynomial uses only
finitely many indeterminates. The numbers
$\tau(u_{i_1}\cdots u_{i_m})$ are the \emph{moments} of $U$. For a tuple
of matrices the trace used to define the law is $\tr_n$.

\begin{defn}\label{micro}
Let $U=(u_i)_{i\in I}$ and $V=(v_j)_{j\in J}$ be countable self-adjoint
tuples in $\M$ with disjoint index sets. Choose cutoffs $R_i>\|u_i\|$
and $T_j>\|v_j\|$. For a neighborhood $\OO$ of $\lambda_{U,V}$ in the
topology of pointwise convergence on polynomials, the set of
\emph{microstates} is
\[
 \Gamma_n(\OO)=\big\{(A,C)\in H_n^I\times H_n^J:
 \|A_i\|\leq R_i,\ \|C_j\|\leq T_j,\ \lambda_{A,C}\in\OO\big\}.
\]
We suppress the cutoffs in the notation. A \emph{moment neighborhood}
is a neighborhood defined by finitely many inequalities of the form
$|\tr_n(p(A,C))-\tau(p(U,V))|<\delta$. We say that $\M$ \emph{admits
matrix microstates} if, for every finite self-adjoint tuple in $\M$,
every choice of strict cutoffs and every moment neighborhood, there are
microstates in arbitrarily large dimensions.
\end{defn}

The set $\Gamma_n(\OO)$ is invariant under simultaneous unitary
conjugation $(A,C)\mapsto(WAW^*,WCW^*)$, $W\in\U(n)$, where
$WAW^*=(WA_iW^*)_i$.

\begin{defn}\label{entdef}
For $\varnothing\ne F\subseteq I$ finite and $A,A'\in H_n^I$, set
\[
 d_F(A,A')=\max_{i\in F}\nt{A_i-A_i'},\qquad
 d_F^{\orb}(A,A')=\inf_{W\in\U(n)}d_F(WAW^*,A').
\]
For $\Omega\subseteq H_n^I$ denote by $K^{\orb}_{F,\eps}(\Omega)$ the
least cardinality of a family of points $A^{(a)}\in H_n^I$ such that
every $A\in\Omega$ satisfies $d_F^{\orb}(A,A^{(a)})<\eps$ for some $a$.
Write $\pi_I(A,C)=A$. If $\N=W^*(U)$ and $\M=W^*(U,V)$, put
\begin{equation}\label{entropy}
 h(\N:\M)=\sup_{F}\ \sup_{\eps>0}\ \inf_{\OO\ni\lambda_{U,V}}
 \limsup_{n\to\infty}\frac{1}{n^2}
 \log K^{\orb}_{F,\eps}\big(\pi_I\Gamma_n(\OO)\big),
\end{equation}
where the supremum ranges over finite nonempty $F\subseteq I$ and
positive $\eps$, and $\log0=-\infty$. This is the \emph{$1$-bounded
entropy of $\N$ in the presence of $\M$}.
\end{defn}

The functions $d_F$ and $d_F^{\orb}$ are symmetric and satisfy the
triangle inequality. The number $K^{\orb}_{F,\eps}(\Omega)$ increases
when $\Omega$ or $F$ increases or $\eps$ decreases.

\begin{prop}[Definition A.3 and Theorem A.9 in \cite{HJK}]\label{indep}
The quantity \eqref{entropy} does not depend on the choice of the
generating tuple $U$ of $\N$, of the tuple $V$ such that $(U,V)$
generates $\M$, or of the cutoffs. In particular, when estimating
$h(\N:\M)$ we may include any prescribed elements of $\M$ among the
coordinates of $V$.
\end{prop}

\begin{lem}\label{hsign}
Let $\N\subseteq\M$ be separable tracial von Neumann algebras.
\begin{conditions}
\item If $\M$ admits matrix microstates, then $h(\N:\M)\geq0$.
\item If $h(\N:\M)\ne-\infty$ for some $\N$, then $\M$ admits matrix
microstates.
\end{conditions}
\end{lem}
\begin{proof}
(1) Let $\OO$ be a moment neighborhood of $\lambda_{U,V}$. Only finitely
many coordinates occur in the polynomials defining $\OO$. We take
microstates for these coordinates and set the remaining coordinates
equal to zero. This gives $\pi_I\Gamma_n(\OO)\ne\varnothing$, hence
$K^{\orb}_{F,\eps}(\pi_I\Gamma_n(\OO))\geq1$, for infinitely many $n$.
So every upper limit in \eqref{entropy} is nonnegative.

(2) Suppose that some finite self-adjoint tuple $Y$ of $\M$, with some
cutoffs, has no microstates for some moment neighborhood in all
sufficiently large dimensions. By Proposition~\ref{indep} we may
compute $h(\N:\M)$ with $Y$ among the coordinates of $V$ and with these
cutoffs. Then $\Gamma_n(\OO)=\varnothing$ for a suitable $\OO$ and all
large $n$, so the infimum in \eqref{entropy} is $-\infty$ for all $F$
and $\eps$, and $h(\N:\M)=-\infty$.
\end{proof}

\subsection{Gaussian random matrices}
Equip $H_n^d$ with the real inner product
$\langle C,U\rangle_{\rm HS}=\sum_{j=1}^d\Tr(C_jU_j)$ and denote its norm
by $\|\cdot\|_{\rm HS}$, so that $\|C\|_{\rm HS}^2=n\sum_j\nt{C_j}^2$. Let
$G=(G_1,\ldots,G_d)$ be a random element of $H_n^d$ with density
proportional to $\exp(-n\|G\|_{\rm HS}^2/2)$ with respect to Lebesgue
measure. Then $G_1,\ldots,G_d$ are independent matrices from the
\emph{Gaussian unitary ensemble}: the diagonal entries of $G_i$ are
real Gaussian variables of variance $1/n$, the real and imaginary parts
of the entries above the diagonal are real Gaussian variables of
variance $1/(2n)$, and all these variables are independent and
centered. Consequently
\begin{equation}\label{cov}
 \E\,(G_i)_{ab}(G_j)_{ce}=n^{-1}\delta_{ij}\delta_{ae}\delta_{bc}.
\end{equation}

\begin{prop}[Wick's formula; Chapter 1 in \cite{MS}]\label{isserlis}
Let $g_1,\ldots,g_m$ be complex linear combinations of a centered real
Gaussian family. If $m$ is odd, then $\E[g_1\cdots g_m]=0$. If $m$ is
even, then
$\E[g_1\cdots g_m]=\sum_\pi\prod_{\{j,j'\}\in\pi}\E[g_jg_{j'}]$,
where the sum is over all pairings $\pi$ of $\{1,\ldots,m\}$.
\end{prop}

\subsection{Three theorems from the literature}
Besides Connes' theorem, the proof of the main theorem depends on the
following results.

\begin{thm}[Theorem 2.6 and Corollary 3.1 in \cite{HJK}]\label{HJKentropy}
Let $1<t\leq\infty$ and $\M=L(\F_t)$. A von Neumann subalgebra
$\A\subseteq\M$ is amenable if and only if $h(\A:\M)=0$.
\end{thm}

\begin{thm}[Theorem 1.1 in \cite{HJK}]\label{HJKcoarse}
Let $1<t\leq\infty$ and let $\B$ be a maximal amenable subalgebra of
$\M=L(\F_t)$. Then the inclusion $\B\subseteq\M$ is coarse.
\end{thm}

\begin{thm}[Theorem 0.1 in \cite{P14}; see also \cite{P95}]\label{popafree}
Let $\M$ be a separable type $\mathrm{II}_1$ factor, let $\nu$ be a free
ultrafilter on $\Nat$, and let $\N\subseteq\M^\nu$ be a separable von
Neumann subalgebra. Then there is a diffuse abelian von Neumann
subalgebra $\A\subseteq\M^\nu$ such that $\A$ and $\N$ are free.
\end{thm}

Theorem~\ref{popafree} is the special case of
\cite[Theorem~0.1]{P14} in which the constant sequence of factors $\M$
is used and the subalgebra of the ultraproduct considered there is the
whole of $\M^\nu$, whose relative commutant is $\C1$.

\section{Three formulations of multiple mixing}\label{formulations}

In this section we prove that the three assertions of the main theorem
are equivalent for every diffuse inclusion with separable predual. The
following lemma compares Popa's definition, which uses unitaries and a
joint limit, with the formulation by bounded sequences.

\begin{lem}\label{unitaryvsbounded}
Let $\B\subseteq\M$ be a diffuse subalgebra of a separable tracial von
Neumann algebra and let $k\geq1$. Then the following conditions are
equivalent.
\begin{conditions}
\item The inclusion $\B\subseteq\M$ is $k$-mixing.
\item For all $x_0,\ldots,x_k\in\M\ominus\B$ and all bounded sequences
$(b_{j,n})_{n\geq1}$ in $\B$ with $b_{j,n}\wk0$ for $1\leq j\leq k$, the
limit \eqref{mix} holds.
\end{conditions}
\end{lem}
\begin{proof}
(1)$\Rightarrow$(2). Multiplying each sequence by a positive constant,
we may assume $\|b_{j,n}\|\leq1$ for all $j$ and $n$. Fix $\eps>0$ and
let $V$ be a weak neighborhood of $0$ as in \eqref{popamix}; we may
assume that $V$ is weakly open. Since $b_{j,n}\wk0$ for each of the
finitely many $j$, there is $n_0$ such that $b_{j,n}\in V$ for all $j$
and all $n\geq n_0$. Fix $d\in\B$ with $\|d\|_2\leq1$ and consider
\[
 \Phi(c_1,\ldots,c_k)=\tau(d^*x_0c_1x_1\cdots c_kx_k),
 \qquad c_1,\ldots,c_k\in(\B)_1 .
\]
By traciality, $\Phi$ is of the form $c_j\mapsto\tau(a\,c_j)$ with
$a\in\M$ when the other variables are fixed; hence $\Phi$ is weakly
continuous in each variable separately. If
$u_1,\ldots,u_k\in\U(\B)\cap V$, then by \eqref{condexp},
\eqref{holder} and \eqref{popamix},
\[
 |\Phi(u_1,\ldots,u_k)|
 =|\tau(d^*E_{\B}(x_0u_1x_1\cdots u_kx_k))|
 \leq\|E_{\B}(x_0u_1x_1\cdots u_kx_k)\|_2<\eps .
\]
By Lemma~\ref{unitaries}, $\U(\B)$ is weakly dense in $(\B)_1$; since
$V$ is weakly open, $\U(\B)\cap V$ is weakly dense in $(\B)_1\cap V$.
Using the separate continuity of $\Phi$, we extend the bound
$|\Phi|\leq\eps$ one variable at a time: first to
$c_1\in(\B)_1\cap V$ and $u_2,\ldots,u_k\in\U(\B)\cap V$, then to
$c_1,c_2\in(\B)_1\cap V$ and $u_3,\ldots,u_k\in\U(\B)\cap V$, and so on.
Thus $|\Phi(c_1,\ldots,c_k)|\leq\eps$ for all
$c_1,\ldots,c_k\in(\B)_1\cap V$. For $n\geq n_0$ we may substitute
$c_j=b_{j,n}$. Taking the supremum over $d$ gives
\[
 \|E_{\B}(x_0b_{1,n}x_1\cdots b_{k,n}x_k)\|_2\leq\eps\qquad(n\geq n_0).
\]

(2)$\Rightarrow$(1). By Lemma~\ref{tests}(4), the point $0$ has a
decreasing countable basis of neighborhoods $(V_l)_{l\geq1}$ in
$(\B)_1$ for the weak topology. If (1) fails for some
$x_0,\ldots,x_k$ and some $\eps>0$, then for every $l$ there are
$u_{1,l},\ldots,u_{k,l}\in\U(\B)\cap V_l$ with
$\|E_{\B}(x_0u_{1,l}x_1\cdots u_{k,l}x_k)\|_2\geq\eps$. The sequences
$(u_{j,l})_{l\geq1}$ are bounded and weakly null. This contradicts (2).
\end{proof}

The following lemma reduces freeness over $\B$ to words which begin and
end with a letter of $\M$.

\begin{lem}\label{freecrit}
Let $\B\subseteq\M$ and let $\omega$ be a free ultrafilter on $\Nat$.
The subalgebras $\M$ and $\bzero$ of $\mzero$ are free with amalgamation
over $\B$ if and only if, for all $k\geq1$, all
$x_0,\ldots,x_k\in\M\ominus\B$ and all
$\beta_1,\ldots,\beta_k\in\bzero\ominus\B$,
\begin{equation}\label{startend}
 E_{\bzero}(x_0\beta_1x_1\cdots\beta_kx_k)=0 .
\end{equation}
\end{lem}
\begin{proof}
Suppose that \eqref{startend} holds. It also holds for $k=0$, since
$E_{\bzero}(x_0)=(E_{\B}(x_0))^\omega=0$ by Lemma~\ref{twoexps}. Let $w$
be an alternating word with letters from $\M\ominus\B$ and
$\bzero\ominus\B$. If $w$ is a single letter of $\bzero\ominus\B$,
then $E_{\B}(w)=0$ by definition. Otherwise $w$ contains a letter of
$\M$, and $w=\beta'w'\beta''$, where $w'$ begins and ends with a letter
of $\M\ominus\B$ and $\beta',\beta''\in\bzero$ are the possible first
and last letters of $w$, or $1$. By \eqref{condexp} and
\eqref{startend}, $E_{\bzero}(w)=\beta'E_{\bzero}(w')\beta''=0$, and
by the tower property $E_{\B}(w)=E_{\B}(E_{\bzero}(w))=0$. This is
freeness with amalgamation over $\B$.

Conversely, suppose that $\M$ and $\bzero$ are free over $\B$, and let
$T=x_0\beta_1x_1\cdots\beta_kx_k$. For $v\in\bzero$ write
$v=v_0+v_1$ with $v_0=E_{\B}(v)\in\B$ and $v_1\in\bzero\ominus\B$.
Then $v_1^*T$ is zero or an alternating word of centered letters, so
$E_{\B}(v_1^*T)=0$; and $E_{\B}(v_0^*T)=v_0^*E_{\B}(T)=0$ because $T$
itself is such a word. Hence $\tau(v^*T)=0$ for every $v\in\bzero$,
which means $E_{\bzero}(T)=0$.
\end{proof}

\begin{prop}\label{equiv}
Let $\B\subseteq\M$ be a diffuse subalgebra of a separable tracial von
Neumann algebra. Then the following conditions are equivalent.
\begin{conditions}
\item The inclusion $\B\subseteq\M$ is multiple mixing.
\item For every $k\geq1$, every $x_0,\ldots,x_k\in\M\ominus\B$ and all
bounded weakly null sequences $(b_{j,n})_{n\geq1}$ in $\B$,
$1\leq j\leq k$, the limit \eqref{mix} holds.
\item For every free ultrafilter $\omega$ on $\Nat$, the subalgebras
$\M$ and $\bzero$ are free with amalgamation over $\B$ in $\mzero$.
\end{conditions}
\end{prop}
\begin{proof}
By Lemma~\ref{unitaryvsbounded}, we have (1)$\Leftrightarrow$(2).

(2)$\Rightarrow$(3). Fix $\omega$. By Lemma~\ref{freecrit} it suffices
to prove \eqref{startend}. Let
$\beta_j=(b_{j,n})^\omega\in\bzero\ominus\B$ and
$x_0,\ldots,x_k\in\M\ominus\B$. By Lemma~\ref{twoexps}, each sequence
$(b_{j,n})_n$ converges weakly to zero along $\omega$, and
\[
 \|E_{\bzero}(x_0\beta_1x_1\cdots\beta_kx_k)\|_2
 =\lim_{n\to\omega}\|E_{\B}(x_0b_{1,n}x_1\cdots b_{k,n}x_k)\|_2 .
\]
If this limit were nonzero, there would be $\alpha>0$ and $D\in\omega$
such that the norms on the right side are at least $\alpha$ for all
$n\in D$. Lemma~\ref{extract} gives a subsequence $(n_l)$ in $D$ along
which all the sequences $(b_{j,n_l})_l$ are weakly null. This
contradicts (2).

(3)$\Rightarrow$(2). Let $x_0,\ldots,x_k\in\M\ominus\B$ and let
$(b_{j,n})_n$ be bounded weakly null sequences in $\B$. For every free
ultrafilter $\omega$, the elements $\beta_j=(b_{j,n})^\omega$ belong to
$\bzero\ominus\B$ by Lemma~\ref{twoexps}(2). By (3) and
Lemma~\ref{freecrit}, \eqref{startend} holds, and by
Lemma~\ref{twoexps}(1),
\[
 \lim_{n\to\omega}\|E_{\B}(x_0b_{1,n}x_1\cdots b_{k,n}x_k)\|_2=0 .
\]
If the ordinary limit \eqref{mix} failed, there would be $\alpha>0$ and
an infinite set $D\subseteq\Nat$ on which these norms are at least
$\alpha$. A free ultrafilter containing $D$ would contradict the
displayed limit.
\end{proof}

\section{Coarse bimodules and free independence}\label{secindep}

Throughout this section, $\M$ is a separable type $\mathrm{II}_1$
factor, $\B\subseteq\M$ is a subalgebra, and $\omega$, $\nu$ are free
ultrafilters on $\Nat$, possibly equal.

The following lemma is Popa's bimodule argument from
\cite[Proposition~2.6.3(a)]{P21}, in the form of a statement about
$\mzero$. It is the case of two letters of the identity
\eqref{introword}. We provide a complete proof for the reader's
convenience.

\begin{lem}\label{coarse}
Suppose that the inclusion $\B\subseteq\M$ is coarse. If
$\beta\in\bzero\ominus\B$, $x\in\M\ominus\B$ and $\gamma\in\bzero$,
then $E_{\M}(\beta x\gamma)=0$.
\end{lem}
\begin{proof}
Let $\beta=(b_n)^\omega$ and $\gamma=(c_n)^\omega$ with bounded
sequences in $\B$, and put $K=\sup_n\|b_n\|\sup_n\|c_n\|$. By
Lemma~\ref{twoexps} we have to show that
$\lim_{n\to\omega}\tau(z^*b_nxc_n)=0$ for every $z\in\M$. If $z\in\B$,
then by \eqref{condexp},
\[
 \tau(z^*b_nxc_n)=\tau(c_nz^*b_nx)=\tau(c_nz^*b_nE_{\B}(x))=0 .
\]
Let $z\in\M\ominus\B$. Then $x$ and $z$ are vectors of
$H=L^2(\M)\ominus L^2(\B)$ and $\tau(z^*b_nxc_n)=\ip{b_nxc_n}{z}$. By
hypothesis there is a $\B$-$\B$ bimodular isometry $\Theta$ of $H$ into
a direct sum $\bigoplus_{i}L^2(\B)\otimes L^2(\B)$. Put
$T_n\zeta=b_n\zeta c_n$ on this direct sum; then $\|T_n\|\leq K$ and
\[
 \tau(z^*b_nxc_n)=\ip{T_n\Theta x}{\Theta z}.
\]
If $\zeta=\xi\otimes\eta$ and $\zeta'=\xi'\otimes\eta'$ are elementary
tensors in the same summand, then
\[
 \ip{T_n\zeta}{\zeta'}=\ip{b_n\xi}{\xi'}\,\ip{\eta c_n}{\eta'} .
\]
The first factor tends to zero along $\omega$, because $b_n\to0$ weakly
along $\omega$ by Lemma~\ref{twoexps}(2), and the second factor is
bounded by $\sup_n\|c_n\|\,\|\eta\|\,\|\eta'\|$. If $\zeta$ and
$\zeta'$ are elementary tensors in different summands, the inner product
is zero. Finite sums of elementary tensors are dense in the direct sum,
and $\|T_n\|\leq K$ for all $n$. Hence
$\lim_{n\to\omega}\ip{T_n\zeta}{\zeta'}=0$ for all vectors $\zeta$,
$\zeta'$, in particular for $\zeta=\Theta x$ and $\zeta'=\Theta z$.
\end{proof}

For words with more than two letters of $\bzero$ we need an auxiliary
free family. Popa developed the construction of free independent
sequences in \cite{P95} and its relative ultraproduct form in
\cite{P14}. Set
\[
 \D=\M^\nu,\qquad\RR=\D^\omega .
\]
Then $\M\subseteq\D\subseteq\RR$, where $\D$ is the diagonal copy in
its ultrapower, and $\M\subseteq\mzero\subseteq\RR$, where the
embedding of $\mzero$ in $\D^\omega$ is induced coordinatewise by
$\M\subseteq\D$. The two embeddings of $\M$ into $\RR$ coincide.

\begin{lem}\label{semicircular}
For every $d\geq1$ there is a free standard semicircular family
$S=(S_1,\ldots,S_d)$ in $\D$ such that the algebra $\PP=W^*(S)$ is free
from $\M$ in $\D$ and free from $\mzero$ in $\RR$.
\end{lem}
\begin{proof}
\emph{Step 1: a semicircular element in a diffuse abelian algebra.} Let
$\A\subseteq\D$ be a diffuse abelian subalgebra. As in the proof of
Lemma~\ref{unitaries}, $\A$ contains a separable diffuse subalgebra,
which we identify with $L^\infty[0,1]$ with Lebesgue measure; let $g$ be
the function $u\mapsto u$, a self-adjoint element whose distribution is
Lebesgue measure on $[0,1]$. Let
$\Psi\colon[-2,2]\to[0,1]$ be the distribution function of the
semicircle law, which is continuous and strictly increasing. Then
$\Psi^{-1}(g)\in\A$ is a standard semicircular element, because
$\tau(1_{(-\infty,u]}(\Psi^{-1}(g)))=\tau(1_{[0,\Psi(u)]}(g))=\Psi(u)$.

\emph{Step 2: construction in $\D$.} Put $\N_0=\M$. Assume that
$S_1,\ldots,S_{j-1}$ have been chosen, and let
$\N_{j-1}=W^*(\M,S_1,\ldots,S_{j-1})$, a separable subalgebra of $\D$.
By Theorem~\ref{popafree} there is a diffuse abelian subalgebra
$\A_j\subseteq\D$ which is free from $\N_{j-1}$. By Step~1 it contains a
standard semicircular element $S_j$, and $W^*(S_j)\subseteq\A_j$ is
free from $\N_{j-1}$. By associativity of freeness, the algebras
$\M,W^*(S_1),\ldots,W^*(S_d)$ are free in $\D$. Hence $S$ is a free
standard semicircular family, and, again by associativity,
$\PP=W^*(S)$ is free from $\M$.

\emph{Step 3: freeness in $\RR$.} Let $a_1,\ldots,a_l\in\mzero$ and
$c_1,\ldots,c_l\in\PP$ have trace zero, and write
$a_j=(a_{j,n})^\omega$ with $a_{j,n}\in\M$. Since
$\lim_{n\to\omega}\tau(a_{j,n})=\tau(a_j)=0$, the sequence
$(a_{j,n}-\tau(a_{j,n})1)_n$ also represents $a_j$, so we may assume
that $\tau(a_{j,n})=0$ for all $n$. An alternating product of the
$a_j$ and the $c_j$ in $\RR$ is represented by the sequence of the
corresponding alternating products of the $a_{j,n}$ and the $c_j$ in
$\D$. Each of these has trace zero by Step~2. Hence the product has
trace zero in $\RR$, and $\PP$ is free from $\mzero$.
\end{proof}

The next lemma is a commuting square property.

\begin{lem}\label{square}
For every $z\in\mzero\subseteq\RR$ we have
$E_{\D}(z)=E_{\M}(z)$. In particular $E_{\D}(z)\in\M$.
\end{lem}
\begin{proof}
Let $z=(z_n)^\omega$ with $z_n\in\M$, and let
$z_0=E_{\M}(z)=\wlim_{n\to\omega}z_n\in\M$ (Lemma~\ref{twoexps}).
Denote by $E_{\M}^{\D}$ the conditional expectation of $\D$ onto $\M$.
For $a\in\D$, regarded as a constant sequence in $\RR$,
\[
 \tau(a^*z)=\lim_{n\to\omega}\tau(a^*z_n)
 =\lim_{n\to\omega}\tau(E_{\M}^{\D}(a)^*z_n)
 =\tau(E_{\M}^{\D}(a)^*z_0)=\tau(a^*z_0).
\]
The second and the last equalities hold because $z_n,z_0\in\M$. Since
$z_0\in\D$, this proves $E_{\D}(z)=z_0$.
\end{proof}

The following lemma is the place where the induction hypothesis of
Section~\ref{proofs} will be used.

\begin{lem}\label{reducedwords}
Let $S$ and $\PP$ be as in Lemma~\ref{semicircular}. Let $r\geq1$,
$a_0,\ldots,a_r\in\mzero\ominus\M$ and $c_1,\ldots,c_r\in\PP$ with
$\tau(c_j)=0$. Then
\[
 E_{\D}(a_0c_1a_1c_2\cdots c_ra_r)=0 .
\]
\end{lem}
\begin{proof}
Put $w=a_0c_1a_1\cdots c_ra_r\in\RR$ and $\N=W^*(\M,\PP)\subseteq\D$.

\emph{Step 1: $w$ is orthogonal to $L^2(\N)$.} Since
$a_j\in\mzero\ominus\M$, we have $\tau(a_j)=0$, so $w$ is a reduced
word in $W^*(\mzero,\PP)=\mzero*\PP$ (Lemma~\ref{semicircular}). Let
$w'$ be a reduced word in $\N=\M*\PP$; it is also a reduced word in
$\mzero*\PP$. If the pattern of $w'$ differs from that of $w$, then
$\ip{w}{w'}=0$ by Proposition~\ref{fock}. If the patterns coincide,
then $w'=a_0'c_1'a_1'\cdots c_r'a_r'$ with $a_j'\in\M$, and by
Proposition~\ref{fock},
\[
 \ip{w}{w'}=\ip{a_0}{a_0'}\prod_{j=1}^r\ip{c_j}{c_j'}\ip{a_j}{a_j'}=0,
\]
because $\ip{a_0}{a_0'}=\tau(a_0'^{\,*}E_{\M}(a_0))=0$. Also
$\ip{w}{1}=\tau(w)=0$. The linear span of $1$ and the reduced words of
$\N$ is a $*$-subalgebra which generates $\N$, so it is dense in
$L^2(\N)$. Hence $w\perp L^2(\N)$.

\emph{Step 2: $E_{\D}(w)$ belongs to $\N$.} Write
$a_j=(a_{j,n})^\omega$ with bounded sequences in $\M$. Then $w$ is
represented by the bounded sequence
$w_n=a_{0,n}c_1a_{1,n}\cdots c_ra_{r,n}$, and $w_n\in\N$. By
Lemma~\ref{twoexps} applied to the ultrapower $\RR=\D^\omega$, we have
$E_{\D}(w)=\wlim_{n\to\omega}w_n$, which belongs to $\N$ by
Lemma~\ref{tests}(3).

\emph{Step 3: conclusion.} By Step~2, $y=E_{\D}(w)\in\N\subseteq\D$. By
Step~1, $\|y\|_2^2=\tau(y^*E_{\D}(w))=\tau(y^*w)=\ip{w}{y}=0$.
\end{proof}

\section{An intersection formula}\label{estimate}

In this section, $(\M,\tau)$ is a separable tracial von Neumann
algebra, $\B\subseteq\M$ is an amenable subalgebra,
$X=(x_1,\ldots,x_d)\in\M_{\sa}^d$, and $S=(S_1,\ldots,S_d)$ is a free
standard semicircular family which is free from $\M$ in some tracial
von Neumann algebra $\D\supseteq\M$. For $s>0$ put
\[
 \N_s=W^*(\B,x_1+sS_1,\ldots,x_d+sS_d)=W^*(\B,X+sS)\subseteq\D .
\]
The algebra $\D$ need not be separable, and it will never be
approximated by matrices. Our aim is to bound $h(W^*(\B,Y):\M)$ for a
finite tuple $Y$ in $\M\cap\N_s$ (Proposition~\ref{cost}). The idea is
the following. A microstate $C$ for $X$, perturbed by an independent
Gaussian matrix $sG$, behaves like a microstate for $X+sS$. Since $Y$ is
a function of $\B$ and of $X+sS$, a microstate $D$ for $Y$ can be
recovered, up to a small error, from a microstate of $\B$ and from
$C+sG$. A Gaussian channel with signal of size $\sum_j\|x_j\|^2$ and
noise of size $s^2$ can distinguish only about
$\exp(n^2s^{-2}\sum_j\|x_j\|^2)$ signals. Since $\B$ is amenable, all
its microstates are unitarily conjugate up to a small error. These
three facts bound the number of microstates of $(\B,Y)$ up to unitary
conjugation.

\subsection{Microstates of an amenable algebra}
The next lemma is a finite dimensional form of the uniqueness, up to
unitary conjugacy, of embeddings of a separable amenable tracial von
Neumann algebra into an ultraproduct of matrix algebras; compare
\cite{J}. We give a complete proof because a single common tuple
$A^0$ will be used in all the Gaussian estimates below.

\begin{lem}\label{unique}
Let $b=(b_i)_{i\in I}$ be a countable self-adjoint tuple with fixed
cutoffs such that $\B=W^*(b)$ is amenable. For every finite nonempty
$J\subseteq I$ and every $\delta>0$ there are a moment neighborhood
$\mathcal V$ of $\lambda_b$ and $n_0\geq1$ such that
\[
 d_J^{\orb}(A,A')<\delta\qquad\text{for all }n\geq n_0
 \text{ and all }A,A'\in\Gamma_n(\mathcal V).
\]
\end{lem}
\begin{proof}
Enumerate the monomials in the indeterminates $(t_i)_{i\in I}$ as
$p_1,p_2,\ldots$ and let $\mathcal V_l$ be the moment neighborhood of
$\lambda_b$ defined by the inequalities
$|\lambda(p_i)-\lambda_b(p_i)|<1/l$, $1\leq i\leq l$. Suppose the lemma
fails for $J$ and $\delta$. Then for every $l$ there are $n_l\geq l$ and
$A^{(l)},A'^{(l)}\in\Gamma_{n_l}(\mathcal V_l)$ with
\begin{equation}\label{separated}
 d_J(WA^{(l)}W^*,A'^{(l)})\geq\delta\qquad(W\in\U(n_l)).
\end{equation}
Let $\Q=\prod_{l\to\omega}(M_{n_l}(\C),\tr_{n_l})$ for a free ultrafilter
$\omega$. Since $n_l\to\infty$, $\Q$ is a type $\mathrm{II}_1$ factor.

\emph{Step 1: two embeddings.} For every noncommutative polynomial $p$
we have $\tr_{n_l}(p(A^{(l)}))\to\tau(p(b))$, and the matrices
$A^{(l)}_i$ are bounded by the cutoffs. Applying this to $p^*p$ shows
that $p(b)\mapsto(p(A^{(l)}))^\omega$ is a well defined trace-preserving
$*$-homomorphism of the $*$-algebra $\C\langle b\rangle$ generated by
$b$ into $\Q$. It is isometric for the $2$-norms, so it induces an
isometry of $L^2(\B)$ into $L^2(\Q)$ which intertwines the left
multiplications by elements of $\C\langle b\rangle$. Hence it extends to
a trace-preserving normal $*$-homomorphism $\pi\colon\B\to\Q$ with
$\pi(b_i)=(A^{(l)}_i)^\omega$. In the same way we obtain
$\rho\colon\B\to\Q$ with $\rho(b_i)=(A'^{(l)}_i)^\omega$.

\emph{Step 2: conjugation on a finite dimensional subalgebra.} By
Theorem~\ref{connes} there are a unital finite dimensional
$*$-subalgebra $\mathcal F\subseteq\B$ and $f_i\in\mathcal F$ with
$\|f_i-b_i\|_2<\delta/4$ for $i\in J$. Let $(e^a_{ij})$ be matrix units
of $\mathcal F$, where $a$ labels the simple summands. The projections
$\pi(e^a_{11})$ and $\rho(e^a_{11})$ have the same trace in the factor
$\Q$, so there is a partial isometry $v_a\in\Q$ with
$v_a^*v_a=\pi(e^a_{11})$ and $v_av_a^*=\rho(e^a_{11})$. Put
\[
 v=\sum_{a,i}\rho(e^a_{i1})\,v_a\,\pi(e^a_{1i}).
\]
Using the relations of matrix units and $\sum_{a,i}e^a_{ii}=1$ we get
\[
 v^*v=\sum_{a,i}\pi(e^a_{i1})v_a^*\rho(e^a_{11})v_a\pi(e^a_{1i})
     =\sum_{a,i}\pi(e^a_{ii})=1,
\]
similarly $vv^*=1$, and
\[
 v\pi(e^a_{jk})v^*=\rho(e^a_{j1})v_a\pi(e^a_{11})v_a^*\rho(e^a_{1k})
 =\rho(e^a_{jk}).
\]
Thus $v$ is a unitary of $\Q$ with $v\pi(f)v^*=\rho(f)$ for all
$f\in\mathcal F$. For $i\in J$ it follows that
\[
 \|v\pi(b_i)v^*-\rho(b_i)\|_2
 \leq\|\pi(b_i-f_i)\|_2+\|\rho(f_i-b_i)\|_2<\delta/2 .
\]

\emph{Step 3: lifting.} Let $(V_l)$ be a bounded sequence representing
$v$, and let $V_l=U_l|V_l|$ with $U_l\in\U(n_l)$. Since
$|t-1|\leq|t^2-1|$ for $t\geq0$, we have
$\nt{V_l-U_l}=\nt{|V_l|-1}\leq\nt{V_l^*V_l-1}$ with $n=n_l$, which tends
to zero along $\omega$. Hence $(U_l)$ also represents $v$, and
\[
 \lim_{l\to\omega}\max_{i\in J}
 \big\|U_lA^{(l)}_iU_l^*-A'^{(l)}_i\big\|_{2,n_l}<\delta/2 .
\]
For some $l$ this contradicts \eqref{separated}.
\end{proof}

\subsection{Gaussian matrices and semicircular elements}
We use the notation of Section~\ref{prelim}. The next three lemmas are
a quantitative form of Voiculescu's theorem \cite{V} that independent
Gaussian matrices are asymptotically free from deterministic matrices.

\begin{lem}\label{genus}
Let $m=2h\geq2$, let $i_1,\ldots,i_m\in\{1,\ldots,d\}$ and let
$D_1',\ldots,D_m'\in M_n(\C)$ be deterministic. Then
\begin{equation}\label{genuseq}
 \E\tr_n(G_{i_1}D'_1G_{i_2}D'_2\cdots G_{i_m}D'_m)
 =\sum_{\pi}n^{\cyc(\pi\gamma)-1-h}
 \prod_{(j_1\,\cdots\,j_v)\in{\rm Cycles}(\pi\gamma)}
    \tr_n(D'_{j_1}\cdots D'_{j_v}),
\end{equation}
where the sum is over all pairings $\pi$ of $\{1,\ldots,m\}$ respecting
$i$. If $m$ is odd, the left side is zero.
\end{lem}
\begin{proof}
Writing out the matrix product, with the convention that the column
index of $D_j'$ is the row index $a_{\gamma(j)}$ of the next Gaussian
matrix, the left side is
\[
 \frac1n\sum_{a_1,\ldots,a_m}\sum_{b_1,\ldots,b_m}
 \E\Big[\prod_{j=1}^m(G_{i_j})_{a_j b_j}\Big]
       \prod_{j=1}^m(D'_j)_{b_j a_{\gamma(j)}} .
\]
By Proposition~\ref{isserlis} the expectation vanishes for odd $m$, and
for even $m$ it is a sum over pairings $\pi$. By \eqref{cov}, a block
$\{j,j'\}$ contributes
$n^{-1}\delta_{i_ji_{j'}}\delta_{a_jb_{j'}}\delta_{b_ja_{j'}}$. Hence
only pairings respecting $i$ contribute, each with a factor $n^{-h}$ and
with the constraints $b_j=a_{\pi(j)}$ for all $j$. The remaining sum is
$\sum_{a}\prod_j(D'_j)_{a_{\pi(j)}a_{\gamma(j)}}$. The column index
$a_{\gamma(j)}$ of $D'_j$ is the row index $a_{\pi(j')}$ of $D'_{j'}$
exactly when $j'=\pi\gamma(j)$, and each index $a_l$ occurs once as a
row index and once as a column index. Therefore the sum factorizes over
the cycles of $\pi\gamma$, a cycle $(j_1\,\cdots\,j_v)$ giving
$\Tr(D'_{j_1}\cdots D'_{j_v})=n\tr_n(D'_{j_1}\cdots D'_{j_v})$. The
total power of $n$ is $-1-h+\cyc(\pi\gamma)$.
\end{proof}

\begin{lem}\label{cycles}
Let $\pi$ be a pairing of $\{1,\ldots,2h\}$. Then
$\cyc(\pi\gamma)\leq h+1$ and $\cyc(\pi\gamma)\equiv h+1\pmod2$.
Moreover $\cyc(\pi\gamma)=h+1$ if and only if $\pi$ is noncrossing.
\end{lem}
\begin{proof}
A permutation $\sigma$ of $m$ points has sign $(-1)^{m-\cyc\sigma}$.
Here $m=2h$, $\pi$ has sign $(-1)^h$ and $\gamma$ has sign $-1$, so
$(-1)^{\cyc(\pi\gamma)}=(-1)^{h+1}$. This is the parity statement.

Write $\pi=t_1\cdots t_h$ as a product of commuting transpositions.
Left multiplication of a permutation by a transposition $(a\ b)$ splits
a cycle into two if $a$ and $b$ lie in the same cycle, and joins two
cycles if they lie in different cycles. Starting from $\gamma$, which
has one cycle, $h$ multiplications give at most $h+1$ cycles, with
equality if and only if every step splits. Suppose that $\pi$ has two
crossing blocks $\{a,b\}$ and $\{c,e\}$ with $a<c<b<e$, and apply these
two transpositions first. The permutation $(a\ b)\gamma$ has two cycles,
whose supports are the two arcs into which $a$ and $b$ cut the cyclic
order, and $c$, $e$ lie in different arcs. Hence the second step joins,
and $\cyc(\pi\gamma)\leq1+(h-2)=h-1$.

Let $\pi$ be noncrossing; we prove $\cyc(\pi\gamma)=h+1$ by induction on
$h$. For $h=1$, $\pi=\gamma=(1\ 2)$ and $\pi\gamma$ is the identity,
with two cycles. For $h\geq2$, a block $\{a,b\}$ with $a<b$ and $b-a$
minimal has $b=a+1$, since a block with an element strictly between $a$
and $b$ would be shorter or would cross $\{a,b\}$. Then
$\pi\gamma(a)=\pi(a+1)=a$, so $(a)$ is a cycle of $\pi\gamma$. Remove
$a$ and $a+1$, and let $\pi'$ and $\gamma'$ be the induced noncrossing
pairing and long cycle on the remaining $2h-2$ points. Then
$\pi\gamma(\gamma^{-1}(a))=\pi(a)=a+1$ and
$\pi\gamma(a+1)=\pi(\gamma(a+1))=\pi'\gamma'(\gamma^{-1}(a))$, while
$\pi\gamma=\pi'\gamma'$ on the other points. So the cycles of
$\pi\gamma$ are $(a)$ and those of $\pi'\gamma'$, with $a+1$ inserted
into one of them. Hence $\cyc(\pi\gamma)=1+\cyc(\pi'\gamma')=1+h$.
\end{proof}

\begin{lem}\label{wick}
Let $p$ be a noncommutative polynomial in $l+d$ self-adjoint
indeterminates. There is a polynomial $f_p$ in finitely many moments of
an $l$-tuple such that for every $K>0$ there is $C_{p,K}<\infty$ with
\begin{equation}\label{wickbound}
 \left|\E\tr_n(p(D,G))-f_p(\lambda_D)\right|\leq C_{p,K}n^{-2}
\end{equation}
for all $n$ and all deterministic $D\in H_n^l$ with
$\max_j\|D_j\|\leq K$. For every self-adjoint $l$-tuple $D_0$ in $\M$
one has $f_p(\lambda_{D_0})=\tau(p(D_0,S))$.
\end{lem}
\begin{proof}
By linearity we may assume that $p$ is a monomial. If $p$ contains none
of the last $d$ indeterminates, put $f_p(\lambda_D)=\lambda_D(p)$; both
assertions are trivial. Otherwise, by cyclicity of the trace,
$\tr_n(p(D,G))=\tr_n(G_{i_1}D'_1\cdots G_{i_m}D'_m)$, where each $D'_j$
is a monomial in $D$, possibly $1$, and the same rewriting holds for
$\tau(p(D_0,S))$. If $m$ is odd, put $f_p=0$; the expectation vanishes
by Lemma~\ref{genus} and $\tau(p(D_0,S))=0$ by
Proposition~\ref{freewick}. If $m=2h$, define
\[
 f_p(\lambda_D)=\sum_{\pi\ \mathrm{noncrossing}}
 \ \prod_{(j_1\,\cdots\,j_v)\in{\rm Cycles}(\pi\gamma)}
    \lambda_D(D'_{j_1}\cdots D'_{j_v}),
\]
the sum being over the noncrossing pairings respecting $i$. This is a
polynomial in finitely many moments. By Lemma~\ref{genus} and
Lemma~\ref{cycles}, $\E\tr_n(p(D,G))-f_p(\lambda_D)$ is the sum of the
terms of \eqref{genuseq} with crossing $\pi$, and each of these carries
a factor $n^{-2g}$ with $g\geq1$. If $\|D_j\|\leq K$, each product of
traces is bounded by $\max(1,K)^{\deg p}$, and the number of pairings
depends only on $m$. This gives \eqref{wickbound}. Finally,
$f_p(\lambda_{D_0})=\tau(p(D_0,S))$ by Proposition~\ref{freewick},
because $S$ is free from $\M$.
\end{proof}

The following lemma says that few Gaussian perturbations with bounded
centers can be distinguished from each other.

\begin{lem}\label{pack}
For $s>0$ and $C\in H_n^d$ let $\nu_C$ denote the distribution of $C+sG$
on $H_n^d$. Suppose that $\mathcal E_1,\ldots,\mathcal E_N$ are pairwise
disjoint Borel subsets of $H_n^d$ and
$C^{(1)},\ldots,C^{(N)}\in H_n^d$ satisfy
\[
 \nu_{C^{(a)}}(\mathcal E_a)\geq\tfrac12,\qquad
 \sum_{j=1}^d\nt{C^{(a)}_j}^2\leq L\qquad(1\leq a\leq N).
\]
Then $N\leq4\exp(n^2L/s^2)$.
\end{lem}
\begin{proof}
The density of $\nu_C$ at $U$ is proportional to
$\exp(-n\|U-C\|_{\rm HS}^2/(2s^2))$, with the same constant for every
$C$. Since
$\|U-C\|_{\rm HS}^2-\|U\|_{\rm HS}^2
=-2\langle C,U\rangle_{\rm HS}+\|C\|_{\rm HS}^2$, we get
\[
 \rho_C(U):=\frac{d\nu_C}{d\nu_0}(U)
 =\exp\left(\frac n{s^2}\langle C,U\rangle_{\rm HS}
              -\frac n{2s^2}\|C\|_{\rm HS}^2\right).
\]
A direct computation gives
$\rho_C^2=\exp(n\|C\|_{\rm HS}^2/s^2)\,\rho_{2C}$. Since
$\int\rho_{2C}\,d\nu_0=\nu_{2C}(H_n^d)=1$ and
$\|C\|_{\rm HS}^2=n\sum_j\nt{C_j}^2$,
\[
 \int\rho_C^2\,d\nu_0
 =\exp\left(\frac{n^2}{s^2}\sum_{j=1}^d\nt{C_j}^2\right).
\]
For $C=C^{(a)}$, the Cauchy--Schwarz inequality in $L^2(\nu_0)$ implies
\[
 \frac14\leq\nu_C(\mathcal E_a)^2
 =\left(\int1_{\mathcal E_a}\rho_C\,d\nu_0\right)^2
 \leq\nu_0(\mathcal E_a)\int\rho_C^2\,d\nu_0
 \leq\nu_0(\mathcal E_a)\exp(n^2L/s^2).
\]
All the sets are now measured by the same probability measure $\nu_0$.
Summing over $a$ and using disjointness, we get
$N/4\leq\exp(n^2L/s^2)\sum_a\nu_0(\mathcal E_a)\leq\exp(n^2L/s^2)$.
\end{proof}

\subsection{Uniform polynomial approximation}
Fix a countable self-adjoint generating tuple $b=(b_i)_{i\in I}$ of $\B$
and a countable self-adjoint generating tuple $Z$ of $\M$. For a tuple
$Y=(y_1,\ldots,y_q)\in(\M\cap\N_s)_{\sa}^q$ we use the joint law of
$(b,Y,X,Z)$, with fixed strict cutoffs, and we denote a joint microstate
by $(A,D,C,L')$: thus $A$ models $b$, $D$ models $Y$, $C$ models $X$
and $L'$ models $Z$. The semicircular variables are not modelled by
matrices; they are replaced by the Gaussian tuple $G$ only after these
matrices have been chosen.

\begin{lem}\label{lipschitz}
Let $f$ be a polynomial in finitely many moments of a self-adjoint
tuple, and let $K>0$. There is $K_f<\infty$ such that for all $n$ and
all tuples $U,U'$ of matrices in $H_n$ of norm at most $K$,
\[
 |f(\lambda_U)-f(\lambda_{U'})|\leq K_f\max_j\nt{U_j-U_j'},
\]
where the maximum is over the finitely many coordinates occurring in
$f$.
\end{lem}
\begin{proof}
For a single moment this is Lemma~\ref{telescope} in
$(M_n(\C),\tr_n)$. All the moments occurring in $f$ are bounded in
absolute value by a power of $\max(1,K)$, and a polynomial is Lipschitz
on bounded sets.
\end{proof}

\begin{lem}\label{uniform}
Let $F\subseteq I$ be finite and let $r>0$. There are a nonempty finite
set $J$ with $F\subseteq J\subseteq I$, noncommutative polynomials
$P_1,\ldots,P_q$, a number $0<\delta<r$, and a moment neighborhood
$\OO_0$ of $\lambda_{b,Y,X,Z}$ with the following property. For all
sufficiently large $n$, all $(A,D,C,L')\in\Gamma_n(\OO_0)$ and every
$A^0\in H_n^I$ satisfying the cutoffs of $b$ and $d_J(A,A^0)<\delta$,
\begin{equation}\label{unif}
 \E\sum_{\ell=1}^q\nt{P_\ell(A_J^0,C+sG)-D_\ell}^2<\frac{r^2}2 .
\end{equation}
\end{lem}
\begin{proof}
The unital $*$-algebra generated by $b$ and $X+sS$ is dense in
$L^2(\N_s)$ by Kaplansky's density theorem. Since $y_\ell\in\N_s$ and
$q$ is finite, we may choose a finite set $J\supseteq F$ of indices and
noncommutative polynomials $P_\ell$ such that
\begin{equation}\label{poly}
 \sum_{\ell=1}^q\|P_\ell(b_J,X+sS)-y_\ell\|_2^2<\frac{r^2}8 .
\end{equation}
For tuples of indeterminates $(a,d,c,g)$ set
$Q_\ell=P_\ell(a,c+sg)-d_\ell$ and $Q=\sum_{\ell=1}^qQ_\ell^*Q_\ell$.
Then the left side of \eqref{poly} is $\tau(Q(b_J,Y,X,S))$. Since
$y_1,\ldots,y_q\in\M$, the family $S$ is free from the whole tuple
$(b_J,Y,X)$, and Lemma~\ref{wick} gives
$f_Q(\lambda_{b_J,Y,X})<r^2/8$. As $f_Q$ depends on finitely many
moments, there is a moment neighborhood $\OO_0$ such that
$f_Q(\lambda_{A_J,D,C})<r^2/4$ on $\Gamma_n(\OO_0)$ for every $n$.

Let $K$ be the largest cutoff of the coordinates occurring in $f_Q$. By
Lemma~\ref{lipschitz} there is $K_Q$, independent of $n$, with
\[
 |f_Q(\lambda_{A_J^0,D,C})-f_Q(\lambda_{A_J,D,C})|\leq K_Q\,d_J(A,A^0).
\]
Choose $\delta<r$ such that $K_Q\delta<r^2/8$, and let $n$ be so large
that the error $C_{Q,K}n^{-2}$ in \eqref{wickbound} is less than
$r^2/8$. The left side of \eqref{unif} is
$\E\tr_n(Q(A_J^0,D,C,G))$, and
\[
 \E\tr_n(Q(A_J^0,D,C,G))\leq f_Q(\lambda_{A_J^0,D,C})+\frac{r^2}8
 <\frac{r^2}4+\frac{r^2}8+\frac{r^2}8=\frac{r^2}2 .\qedhere
\]
\end{proof}

\subsection{The entropy estimate}
We keep the notation of the previous subsection. Fix cutoffs
$R_j>\|x_j\|$ for $X$, a finite nonempty set $F\subseteq I$ and
$\eps>0$. Put $r=\eps/4$ and take $J$, $P_\ell$, $\delta$ and $\OO_0$
from Lemma~\ref{uniform}. For $A^0\in H_n^I$ put
\[
 \Omega_n(A^0)=\{(A,D,C,L')\in\Gamma_n(\OO_0):d_J(A,A^0)<\delta\}.
\]

\begin{lem}\label{count}
Let $n$ be large enough for Lemma~\ref{uniform}, and let $A^0\in H_n^I$
satisfy the cutoffs of $b$. Suppose that
$(A^{(a)},D^{(a)},C^{(a)},L'^{(a)})\in\Omega_n(A^0)$, $1\leq a\leq N$,
and that $\max_\ell\nt{D^{(a)}_\ell-D^{(a')}_\ell}\geq2r$ for
$a\ne a'$. Then
\[
 N\leq4\exp\Big(\frac{n^2}{s^2}\sum_{j=1}^dR_j^2\Big).
\]
\end{lem}
\begin{proof}
In $H_n^d$ consider the open sets
\[
 \mathcal E_a=\Big\{U:\sum_{\ell=1}^q
           \nt{P_\ell(A_J^0,U)-D_\ell^{(a)}}^2<r^2\Big\}.
\]
If $U\in\mathcal E_a\cap\mathcal E_{a'}$, then for every $\ell$,
\[
 \nt{D_\ell^{(a)}-D_\ell^{(a')}}
 \leq\nt{D_\ell^{(a)}-P_\ell(A_J^0,U)}
      +\nt{P_\ell(A_J^0,U)-D_\ell^{(a')}}<2r ,
\]
so $a=a'$. Thus the sets $\mathcal E_a$ are pairwise disjoint; this is
where the common tuple $A_J^0$ is needed. By Markov's inequality and
\eqref{unif}, applied to the microstate with index $a$ and to $A^0$,
\[
 1-\nu_{C^{(a)}}(\mathcal E_a)
 \leq r^{-2}\,\E\sum_{\ell=1}^q
 \nt{P_\ell(A_J^0,C^{(a)}+sG)-D_\ell^{(a)}}^2<\frac12 .
\]
Since $\nt{C_j^{(a)}}\leq\|C_j^{(a)}\|\leq R_j$, Lemma~\ref{pack} with
$L=\sum_jR_j^2$ gives the bound.
\end{proof}

\begin{prop}\label{cost}
Let $\B\subseteq\M$ be an amenable subalgebra of a separable tracial
von Neumann algebra. With the notation above, for every $s>0$ and every
finite self-adjoint tuple $Y$ in $\M\cap\N_s$,
\begin{equation}\label{costeq}
 h(W^*(\B,Y):\M)\leq\frac1{s^2}\sum_{j=1}^d\|x_j\|^2 .
\end{equation}
\end{prop}
\begin{proof}
By Proposition~\ref{indep} we compute the left side with the generating
tuple $(b,Y)$ of $W^*(\B,Y)$ and the tuple $(X,Z)$. Every finite set of
coordinates of $(b,Y)$ is contained in the set
$F'=F\cup\{1,\ldots,q\}$ of coordinates of $(b_F,Y)$ for some finite
nonempty $F\subseteq I$, and covering numbers increase with the
coordinate set. So it suffices to bound, for $F$ and $\eps$ as above,
the number $K^{\orb}_{F',\eps}(\Pi_n)$, where $\Pi_n$ is the projection
of $\Gamma_n(\OO)$ onto the coordinates $(A,D)$ and $\OO$ is a suitable
neighborhood.

\emph{Step 1: simultaneous conjugation.} Apply Lemma~\ref{unique} to
$J$ and $\delta$, and let $\OO\subseteq\OO_0$ be the moment
neighborhood of $\lambda_{b,Y,X,Z}$ obtained by requiring in addition
that the law of the $b$-coordinates lies in $\mathcal V$. Let
$n\geq n_0$ be large enough for Lemma~\ref{uniform}. If
$\Gamma_n(\OO)=\varnothing$, then $K^{\orb}_{F',\eps}(\Pi_n)=0$.
Otherwise fix one microstate in $\Gamma_n(\OO)$ and let $A^0$ be its
$b$-part. For every $(A,D,C,L')\in\Gamma_n(\OO)$ we have
$A,A^0\in\Gamma_n(\mathcal V)$, so by Lemma~\ref{unique} there is
$W\in\U(n)$ with $d_J(WAW^*,A^0)<\delta$. By unitary invariance,
\[
 (WAW^*,WDW^*,WCW^*,WL'W^*)\in\Omega_n(A^0).
\]

\emph{Step 2: a separated family.} By Lemma~\ref{count}, a family in
$\Omega_n(A^0)$ whose $D$-parts are pairwise $2r$-separated has at most
$4\exp(n^2s^{-2}\sum_jR_j^2)$ members. Choose such a family
$(A^{(a)},D^{(a)},C^{(a)},L'^{(a)})$, $1\leq a\leq N$, which is maximal.

\emph{Step 3: the joint cover.} We claim that the points
$(A^{(a)},D^{(a)})$ form an orbital $(F',\eps)$-cover of $\Pi_n$. Let
$(A,D,C,L')\in\Gamma_n(\OO)$ and let $W$ be as in Step~1. By maximality
there is $a$ with
$\max_\ell\nt{WD_\ell W^*-D_\ell^{(a)}}<2r=\eps/2$. Moreover, since
$F\subseteq J$,
\[
 d_F(WAW^*,A^{(a)})\leq d_J(WAW^*,A^0)+d_J(A^0,A^{(a)})<2\delta<2r<\eps .
\]
Hence $d^{\orb}_{F'}((A,D),(A^{(a)},D^{(a)}))<\eps$, which proves the
claim. Therefore
\[
 K^{\orb}_{F',\eps}(\Pi_n)\leq4\exp\Big(\frac{n^2}{s^2}\sum_{j=1}^dR_j^2\Big)
\]
for all large $n$. Taking logarithms, dividing by $n^2$ and letting
$n\to\infty$, we see that the infimum over neighborhoods in
\eqref{entropy} is at most $s^{-2}\sum_jR_j^2$ for these $F'$ and
$\eps$. Taking the supremum over $F$ and $\eps$ gives
$h(W^*(\B,Y):\M)\leq s^{-2}\sum_jR_j^2$. Since the left side does not
depend on the cutoffs (Proposition~\ref{indep}), letting
$R_j\downarrow\|x_j\|$ proves \eqref{costeq}.
\end{proof}

\begin{cor}\label{recover}
Suppose that $\M$ admits matrix microstates, that $\B$ is maximal
amenable in $\M$, and that every subalgebra $\A\subseteq\M$ with
$h(\A:\M)=0$ is amenable. Then for every finite self-adjoint tuple $X$
in $\M$ and every unbounded set $\Lambda\subseteq(0,\infty)$,
\begin{equation}\label{intersect}
 \M\cap\bigcap_{s\in\Lambda}W^*(\B,X+sS)=\B .
\end{equation}
\end{cor}
\begin{proof}
Let $y$ belong to the left side of \eqref{intersect}. Then so do
$\operatorname{Re}y$ and $\operatorname{Im}y$. For
$Y=(\operatorname{Re}y,\operatorname{Im}y)$, Lemma~\ref{hsign}(1) and
Proposition~\ref{cost} yield
\[
 0\leq h(W^*(\B,y):\M)\leq\frac1{s^2}\sum_{j=1}^d\|x_j\|^2
 \qquad(s\in\Lambda).
\]
Letting $s$ tend to infinity in $\Lambda$ gives $h(W^*(\B,y):\M)=0$.
Thus $W^*(\B,y)$ is amenable by hypothesis. Since $\B$ is maximal
amenable and $\B\subseteq W^*(\B,y)$, we get $W^*(\B,y)=\B$, i.e.,
$y\in\B$. The opposite inclusion is immediate.
\end{proof}

\begin{rem}\label{fixedS}
The family $S$ in \eqref{intersect} is fixed. For each $s$ we first
complete the entropy estimate, including the supremum over the covering
radii. The approximating polynomials in \eqref{poly} may depend on both
$s$ and $r$. No uniform approximation as $s\to\infty$ is needed.
\end{rem}

\section{Proof of the main theorem}\label{proofs}

Throughout this section, $1<t\leq\infty$, $\M=L(\F_t)$ and $\B$ is a
maximal amenable subalgebra of $\M$. Recall that $\M$ is a separable
type $\mathrm{II}_1$ factor. We first collect the consequences of the
results of Hayes, Jekel and Kunnawalkam Elayavalli which will be used.

\begin{lem}\label{standing}
With $\B\subseteq\M=L(\F_t)$ as above, the following statements hold.
\begin{conditions}
\item $\B$ is diffuse.
\item $h(\B:\M)=0$ and $\M$ admits matrix microstates.
\item For every finite self-adjoint tuple $X=(x_1,\ldots,x_d)$ in $\M$,
every free standard semicircular family $S=(S_1,\ldots,S_d)$ which is
free from $\M$ in a tracial von Neumann algebra containing $\M$, and
every unbounded set $\Lambda\subseteq(0,\infty)$,
\[
 \M\cap\bigcap_{s\in\Lambda}W^*(\B,X+sS)=\B .
\]
\end{conditions}
\end{lem}
\begin{proof}
(1) is Lemma~\ref{diffuse}. Since $\B$ is amenable, $h(\B:\M)=0$ by
Theorem~\ref{HJKentropy}, and then $\M$ admits matrix microstates by
Lemma~\ref{hsign}(2). This proves (2). By Theorem~\ref{HJKentropy},
every subalgebra $\A\subseteq\M$ with $h(\A:\M)=0$ is amenable. Hence
the hypotheses of Corollary~\ref{recover} are satisfied, and (3)
follows.
\end{proof}

Fix free ultrafilters $\omega$ and $\nu$ on $\Nat$ and let
$\D=\M^\nu$ and $\RR=\D^\omega$ be as in Section~\ref{secindep}. For
$m\geq1$ consider the following statement.

\begin{quote}
$(\mathrm{W}_m)$\enspace For all
$\beta_1,\ldots,\beta_m\in\bzero\ominus\B$ and all
$x_1,\ldots,x_{m-1}\in\M\ominus\B$,
\[
 E_{\M}(\beta_1x_1\beta_2x_2\cdots x_{m-1}\beta_m)=0 .
\]
\end{quote}

\noindent For fixed data as in $(\mathrm{W}_m)$ and $1\leq p\leq q\leq m$
we put
\[
 A_{p,q}=\beta_px_p\beta_{p+1}\cdots x_{q-1}\beta_q,\qquad
 A_{p,p}=\beta_p .
\]
Thus $A_{p,q}\in\mzero$ is a word of the same type with $q-p+1$ letters
of $\bzero\ominus\B$; we call $q-p+1$ its \emph{length}. The statement
$(\mathrm{W}_m)$ says that every word of length $m$ belongs to
$\mzero\ominus\M$.

The following lemma describes what happens when the coefficients $x_j$
are perturbed by semicircular elements.

\begin{lem}\label{expansion}
Let $m\geq2$, let $\beta_1,\ldots,\beta_m\in\bzero$ and
$x_1,\ldots,x_{m-1}\in\M$, and let $S=(S_1,\ldots,S_{m-1})$ be a tuple
in $\D$. For $s>0$ put
\[
 W(s)=\beta_1(x_1+sS_1)\beta_2(x_2+sS_2)\cdots(x_{m-1}+sS_{m-1})\beta_m
 \in\RR .
\]
Then
\begin{equation}\label{separate}
 W(s)=A_{1,m}+\sum_{r=1}^{m-1}\ \sum_{1\leq i_1<\cdots<i_r\leq m-1}
 s^r\,A_{1,i_1}S_{i_1}A_{i_1+1,i_2}S_{i_2}\cdots S_{i_r}A_{i_r+1,m} ,
\end{equation}
and each of the $r+1\geq2$ words $A_{p,q}$ occurring in a term of the
double sum has length at most $m-1$.
\end{lem}
\begin{proof}
Expand the product by choosing, at each position
$i\in\{1,\ldots,m-1\}$, either $x_i$ or $sS_i$. The choice of $x_i$ at
every position gives $A_{1,m}$. If $sS_i$ is chosen exactly at the
positions $i_1<\cdots<i_r$, then the letters before $S_{i_1}$ form the
word $A_{1,i_1}$, the letters strictly between $S_{i_j}$ and
$S_{i_{j+1}}$ form the word
$\beta_{i_j+1}x_{i_j+1}\cdots\beta_{i_{j+1}}=A_{i_j+1,i_{j+1}}$, and the
letters after $S_{i_r}$ form $A_{i_r+1,m}$. The lengths of these $r+1$
words are $i_1,i_2-i_1,\ldots,m-i_r$. They are positive and their sum is
$m$. As there are at least two of them, each is at most $m-1$. (If
$i_{j+1}=i_j+1$, the word between the two semicircular letters is the
single letter $\beta_{i_j+1}$.)
\end{proof}

\begin{lem}\label{claim1}
Let $m\geq2$ and assume that $(\mathrm{W}_{m'})$ holds for all
$1\leq m'<m$. Let $\beta_1,\ldots,\beta_m\in\bzero\ominus\B$ and let
$x_1,\ldots,x_{m-1}\in\M\ominus\B$ be self-adjoint. Then
\[
 y:=E_{\M}(\beta_1x_1\beta_2\cdots x_{m-1}\beta_m)\in\B .
\]
\end{lem}
\begin{proof}
Let $S=(S_1,\ldots,S_{m-1})$ and $\PP=W^*(S)$ be given by
Lemma~\ref{semicircular} with $d=m-1$, and let $W(s)$ be as in
Lemma~\ref{expansion}. Put $X=(x_1,\ldots,x_{m-1})$.

\emph{Step 1: $E_{\D}(W(s))=y$ for every $s>0$.} Consider a term of the
double sum in \eqref{separate}. Each word $A_{p,q}$ occurring in it has
length $m'\leq m-1$, so $A_{p,q}\in\mzero\ominus\M$ by
$(\mathrm{W}_{m'})$. The letters $S_{i_j}$ belong to $\PP$ and have trace
zero. By Lemma~\ref{reducedwords}, the expectation of this term onto
$\D$ is zero. Hence $E_{\D}(W(s))=E_{\D}(A_{1,m})$, and
$E_{\D}(A_{1,m})=E_{\M}(A_{1,m})=y$ by Lemma~\ref{square}.

\emph{Step 2: $y\in W^*(\B,X+sS)$ for every $s>0$.} Write
$\beta_j=(b_{j,n})^\omega$ with bounded sequences in $\B$. Then
$W(s)$ is represented in $\RR=\D^\omega$ by the bounded sequence
\[
 w_n(s)=b_{1,n}(x_1+sS_1)b_{2,n}\cdots(x_{m-1}+sS_{m-1})b_{m,n}
 \in\N_s:=W^*(\B,X+sS)\subseteq\D .
\]
By Lemma~\ref{twoexps}, applied to $\D\subseteq\D^\omega$, and Step~1,
$y=E_{\D}(W(s))=\wlim_{n\to\omega}w_n(s)$. Since $\N_s$ is weakly
closed, $y\in\N_s$.

\emph{Step 3: conclusion.} The element $y$ belongs to $\M$ and does not
depend on $s$, and the family $S$ is the same for all $s$. Hence
\[
 y\in\M\cap\bigcap_{s>0}W^*(\B,X+sS)=\B
\]
by Lemma~\ref{standing}(3), because $S$ is a free standard semicircular
family which is free from $\M$ in $\D$.
\end{proof}

\begin{lem}\label{claim2}
Let $m\geq2$ and assume that $(\mathrm{W}_{m'})$ holds for all
$1\leq m'<m$. Let $\beta_1,\ldots,\beta_m\in\bzero\ominus\B$ and
$x_1,\ldots,x_{m-1}\in\M\ominus\B$, and let
$y=E_{\M}(\beta_1x_1\beta_2\cdots x_{m-1}\beta_m)$. Then $\tau(ay)=0$
for every $a\in\B$.
\end{lem}
\begin{proof}
Fix $a\in\B$ and put $c=\beta_ma\beta_1\in\bzero$. Although the two end
letters are centered, $c$ can have a nonzero expectation onto $\B$.
Write $c=c_0+c_1$ with $c_0=E_{\B}(c)\in\B$ and
$c_1\in\bzero\ominus\B$. Since $a\in\M$, we have
$\tau(ay)=\tau(aA_{1,m})$.

If $m=2$, then by traciality, Lemma~\ref{twoexps}(2) and
\eqref{condexp},
\[
 \tau(ay)=\tau(a\beta_1x_1\beta_2)=\tau(cx_1)=\tau(E_{\M}(c)x_1)
 =\tau(c_0x_1)=\tau(c_0E_{\B}(x_1))=0 .
\]

Let $m\geq3$ and put $V=A_{2,m-1}$, so that
$A_{1,m}=\beta_1x_1Vx_{m-1}\beta_m$ and $V=\beta_2$ if $m=3$. By
traciality,
\begin{align*}
 \tau(ay)&=\tau(a\beta_1x_1Vx_{m-1}\beta_m)=\tau(x_{m-1}\,c\,x_1V)\\
 &=\tau\big(x_{m-1}\,c_1x_1V\big)+\tau\big(x_{m-1}c_0x_1\,V\big)\\
 &=\tau\big(x_{m-1}E_{\M}(c_1x_1V)\big)
   +\tau\big(x_{m-1}c_0x_1E_{\M}(V)\big).
\end{align*}
The word $c_1x_1V=c_1x_1\beta_2x_2\cdots x_{m-2}\beta_{m-1}$ has length
$m-1$: its letters from $\bzero\ominus\B$ are
$c_1,\beta_2,\ldots,\beta_{m-1}$ and its coefficients
$x_1,\ldots,x_{m-2}$ belong to $\M\ominus\B$. The word $V$ has length
$m-2\geq1$. By $(\mathrm{W}_{m-1})$ and $(\mathrm{W}_{m-2})$, both
expectations vanish. Hence $\tau(ay)=0$.
\end{proof}

\begin{prop}\label{blocks}
Let $1<t\leq\infty$, let $\B$ be a maximal amenable subalgebra of
$\M=L(\F_t)$ and let $\omega$ be a free ultrafilter on $\Nat$. Then
$(\mathrm{W}_m)$ holds for every $m\geq1$.
\end{prop}
\begin{proof}
We argue by induction on $m$. The statement $(\mathrm{W}_1)$ is
Lemma~\ref{twoexps}(3). Let $m\geq2$ and assume $(\mathrm{W}_{m'})$ for
all $m'<m$. The expression in $(\mathrm{W}_m)$ is linear in each $x_j$.
Since $E_{\B}(x_j^*)=E_{\B}(x_j)^*=0$, both $\operatorname{Re}x_j$ and
$\operatorname{Im}x_j$ belong to $\M\ominus\B$, so we may assume that
every $x_j$ is self-adjoint. Let
$y=E_{\M}(\beta_1x_1\beta_2\cdots x_{m-1}\beta_m)$. By
Lemma~\ref{claim1}, $y\in\B$. By Lemma~\ref{claim2} with
$a=y^*\in\B$, $\|y\|_2^2=\tau(y^*y)=0$. Hence $y=0$.
\end{proof}

\begin{rem}\label{lengthtwo}
For $m=2$, the statement $(\mathrm{W}_2)$ also follows from
Theorem~\ref{HJKcoarse} and Lemma~\ref{coarse}; this is Popa's original
argument for $1$-mixing. The induction above does not use the coarseness
theorem: for $m=2$ the only words which occur in Lemma~\ref{claim1} are
the single letters $\beta_1$ and $\beta_2$.
\end{rem}

We are now ready to prove the main theorem.

\begin{thm}\label{mainproof}
Let $1<t\leq\infty$, let $\M=L(\F_t)$ and let $\B\subseteq\M$ be a
maximal amenable von Neumann subalgebra. Then we have the following
results.
\begin{conditions}
\item The inclusion $\B\subseteq\M$ is multiple mixing.
\item For every $k\geq1$, every $x_0,\ldots,x_k\in\M\ominus\B$ and all
bounded sequences $(b_{j,n})_{n\geq1}$ in $\B$ with $b_{j,n}\wk0$ for
$1\leq j\leq k$,
\[
 \lim_{n\to\infty}\|E_{\B}(x_0b_{1,n}x_1\cdots b_{k,n}x_k)\|_2=0 .
\]
\item For every free ultrafilter $\omega$ on $\Nat$, the subalgebras
$\M$ and $\bzero$ are free with amalgamation over $\B$ in $\mzero$.
\end{conditions}
\end{thm}
\begin{proof}
We first prove (3). Fix $\omega$ and let $w=a_1a_2\cdots a_l$ be an
alternating word whose letters belong to $\M\ominus\B$ and to
$\bzero\ominus\B$. If $w$ is a single letter of $\M\ominus\B$, then
$E_{\B}(w)=0$. Otherwise $w$ contains a letter of $\bzero\ominus\B$,
and we can write $w=aWb$, where $W$ begins and ends with a letter of
$\bzero\ominus\B$, and $a,b\in\M$ are the possible first and last
letters of $w$, or $1$. The word $W$ is of the form considered in
$(\mathrm{W}_m)$ for some $m\geq1$, so $E_{\M}(W)=0$ by
Proposition~\ref{blocks}. By the tower property and \eqref{condexp},
\[
 E_{\B}(w)=E_{\B}(E_{\M}(aWb))=E_{\B}(aE_{\M}(W)b)=0 .
\]
This proves (3). Since $\B$ is diffuse by Lemma~\ref{standing}(1) and
$\M$ is separable, (1) and (2) follow from Proposition~\ref{equiv}.
\end{proof}

The following theorem is the intersection formula stated in the
introduction.

\begin{thm}\label{intersectproof}
Let $1<t\leq\infty$ and let $\B$ be a maximal amenable von Neumann
subalgebra of $\M=L(\F_t)$. Let $X=(x_1,\ldots,x_d)$ be a tuple of
self-adjoint elements of $\M$ and let $S=(S_1,\ldots,S_d)$ be a free
standard semicircular family, in a tracial von Neumann algebra
containing $\M$, which is free from $\M$. Then
\[
 \M\cap\bigcap_{s>0}W^*(\B,x_1+sS_1,\ldots,x_d+sS_d)=\B .
\]
\end{thm}
\begin{proof}
This is Lemma~\ref{standing}(3) with $\Lambda=(0,\infty)$.
\end{proof}

The following theorem identifies the von Neumann algebra generated by
$\M$ and $\bzero$.

\begin{thm}\label{amalgamproof}
Let $\B\subseteq\M=L(\F_t)$ be as in Theorem~\ref{mainproof} and let
$\omega$ be a free ultrafilter on $\Nat$. Then there is a
trace-preserving $*$-isomorphism of $\M*_{\B}\bzero$ onto
$W^*(\M,\bzero)\subseteq\mzero$ which restricts to the given embeddings
on $\M$ and on $\bzero$.
\end{thm}
\begin{proof}
Let $\N_1=\M*_{\B}\bzero$ and $\N_2=W^*(\M,\bzero)$. Each $\N_i$ is
generated by a copy of $\M$ and a copy of $\bzero$ which coincide on
$\B$ and are free with amalgamation over $\B$; for $\N_2$ this is
Theorem~\ref{mainproof}(3). In both algebras the restrictions of
$E_{\B}$ to $\M$ and to $\bzero$ are the conditional expectations of
these algebras onto $\B$.

We claim that for $a_1,\ldots,a_l\in\M\cup\bzero$ the element
$E_{\B}(a_1\cdots a_l)\in\B$ is the same whether it is computed in
$\N_1$ or in $\N_2$. We argue by induction on $l$; the case $l=1$ is
clear. Let $l\geq2$. If two consecutive letters belong to the same
algebra, we replace them by their product and apply the induction
hypothesis. Otherwise the word is alternating. Write
$a_j=a_j^\circ+E_{\B}(a_j)$ with $a_j^\circ$ centered over $\B$, and
expand. The term $a_1^\circ\cdots a_l^\circ$ has expectation zero in
both algebras by freeness. In every other term at least one letter is
replaced by an element of $\B$, which can be absorbed into a
neighbouring letter; this term is a product of at most $l-1$ elements of
$\M\cup\bzero$, and the induction hypothesis applies. This proves the
claim.

Since $\tau=\tau\circ E_{\B}$, the traces of all the words in
$\M\cup\bzero$ agree in $\N_1$ and $\N_2$. Let $\N_i^0\subseteq\N_i$ be
the $*$-algebra spanned by these words. It follows that
$\sum_j\lambda_jw_j\mapsto\sum_j\lambda_jw_j$ is a well defined
$*$-isomorphism of $\N_1^0$ onto $\N_2^0$ which preserves the trace,
hence the $2$-norm. It extends to a unitary
$\Theta\colon L^2(\N_1)\to L^2(\N_2)$ which intertwines the left
multiplications by elements of $\N_1^0$ and $\N_2^0$. Therefore
$x\mapsto\Theta x\Theta^*$ maps $\N_1$, acting on $L^2(\N_1)$, onto
$\N_2$, acting on $L^2(\N_2)$, and this is the required isomorphism.
\end{proof}

\begin{rem}\label{final}
(1) A free complement of $\B$ inside $\M$ is not needed in the proof of
Theorem~\ref{mainproof}. In the example
$L(\F_2)=L(\langle a\rangle)*L(\langle b\rangle)$ of the introduction,
assertion (3) of the theorem can be checked directly from the free
product decomposition; the theorem shows
that the same freeness holds for every maximal amenable subalgebra of
$L(\F_t)$.

(2) The distinction between the two ultrapowers matters. The elements
$\beta_j\in\bzero$ are prescribed, whereas Popa's free independence
theorem is used only to choose the auxiliary family $S$ in the second
ultrapower $\D=\M^\nu$.

(3) The specific structure of $L(\F_t)$ enters only through
Theorem~\ref{HJKentropy}, which is used for the existence of matrix
microstates and to identify the intermediate algebra $W^*(\B,y)$ as
amenable. More precisely, the proofs of Theorem~\ref{mainproof},
Theorem~\ref{intersectproof} and Theorem~\ref{amalgamproof} apply to
every maximal amenable subalgebra $\B$ of a separable type
$\mathrm{II}_1$ factor $\M$ which admits matrix microstates and in which
every subalgebra $\A$ with $h(\A:\M)=0$ is amenable.
\end{rem}

\section{AI use declaration}
The author used ChatGPT (OpenAI) to explore the constructions, check calculations and assist in preparing the manuscript. The author takes full responsibility for the contents of this paper.

\end{document}